\documentclass[11pt,a4paper,twoside]{article}
\usepackage[T1]{fontenc}
\usepackage[utf8]{inputenc}
\usepackage[english]{babel}
\usepackage{amsmath,amssymb,amsthm,mathtools}
\usepackage[sc]{mathpazo}
\usepackage[scaled=.89]{helvet}
\usepackage{microtype}
\usepackage[a4paper,inner=30mm,outer=30mm,top=28mm,bottom=29mm,
            headheight=23pt,headsep=7mm,footskip=12mm]{geometry}
\usepackage{enumitem,booktabs,xcolor,tikz}
\usetikzlibrary{arrows.meta,calc}
\usepackage{fancyhdr,titlesec,caption}
\definecolor{pine}{HTML}{075D62}
\definecolor{darkpine}{HTML}{153F46}
\definecolor{slate}{HTML}{475B64}
\definecolor{earth}{HTML}{A14A20}
\definecolor{sea}{HTML}{E0F1EF}
\usepackage[unicode,bookmarksnumbered,hyperfootnotes=false,colorlinks=true,linkcolor=pine,
            citecolor=pine,urlcolor=pine]{hyperref}
\usepackage{bookmark}
\newcommand*{\manuscriptauthor}{Endre Csóka}
\hypersetup{
  pdftitle={Local scales for monotone recursions on trees},
  pdfsubject={Endogeny, weak approximation and one-coordinate perturbations},
  pdfkeywords={recursive tree process, endogeny, monotone map, bivariate uniqueness, factor of iid},
  pdfauthor={\manuscriptauthor},
  pdfdisplaydoctitle=true}
\renewcommand{\headrulewidth}{.35pt}
\renewcommand{\headrule}{\hbox to\headwidth{\color{pine!40}\leaders\hrule height\headrulewidth\hfill}}
\fancypagestyle{first}{\fancyhf{}\renewcommand{\headrulewidth}{0pt}
  \fancyfoot[C]{\sffamily\small\color{slate}\thepage}}
\titleformat{\section}{\large\bfseries\color{darkpine}}{\thesection}{.65em}{}
\titleformat{\subsection}{\normalsize\bfseries}{\thesubsection}{.65em}{}
\titlespacing*{\section}{0pt}{2.8ex plus .6ex minus .3ex}{1.2ex}
\titlespacing*{\subsection}{0pt}{2ex plus .5ex minus .3ex}{.7ex}
\newtheoremstyle{result}{8pt plus 2pt minus 1pt}{7pt plus 2pt minus 1pt}
 {\itshape}{}{\bfseries\color{darkpine}}{.}{.45em}{}
\theoremstyle{result}
\newtheorem{theorem}{Theorem}[section]
\newtheorem{proposition}[theorem]{Proposition}
\newtheorem{lemma}[theorem]{Lemma}
\newtheorem{corollary}[theorem]{Corollary}
\theoremstyle{definition}
\newtheorem{definition}[theorem]{Definition}
\numberwithin{equation}{section}
\setlist[enumerate]{label=\textup{(\roman*)},ref=\textup{(\roman*)},
  leftmargin=2.2em,itemsep=.25ex,topsep=.55ex,parsep=.1ex}
\allowdisplaybreaks[1]
\newcommand{\E}{\mathbb E}
\newcommand{\Prob}{\mathbb P}
\newcommand{\R}{\mathbb R}
\newcommand{\ind}{\mathbf 1}
\newcommand{\Leb}{\mathsf m}
\newcommand{\Law}{\mathcal L}
\newcommand{\M}{\mathcal M}
\newcommand{\PP}{\mathcal P}
\newcommand{\EE}{\mathcal E}
\newcommand{\CC}{\mathcal C}
\newcommand{\JJ}{\mathcal J}
\newcommand{\RR}{\mathcal R}
\newcommand{\id}{\mathrm{id}}
\newcommand{\dd}{\,\mathrm d}
\newcommand{\eps}{\varepsilon}
\newcommand{\U}{\mathbf U}
\newcommand{\xx}{\mathbf x}
\newcommand{\thb}{\theta_b}
\newcommand{\norm}[1]{\lVert #1\rVert}
\newcommand{\ab}[1]{\lvert #1\rvert}
\newcommand{\thref}[1]{Theorem~\ref{#1}}
\newcommand{\lemref}[1]{Lemma~\ref{#1}}
\newcommand{\secref}[1]{Section~\ref{#1}}
\newcommand{\prref}[1]{Proposition~\ref{#1}}
\DeclareMathOperator{\supp}{supp}
\DeclareMathOperator{\dist}{dist}
\DeclareMathOperator{\Var}{Var}
\newcommand{\doi}[1]{\href{https://doi.org/#1}{\textsf{\small doi.org/#1}}}
\begin{document}
\thispagestyle{first}
\enlargethispage{7pt}
\vspace*{-20mm}
\begingroup
  \centering
  {\fontsize{18.5}{22}\selectfont\bfseries\color{darkpine}
   Local scales for monotone recursions on trees\par}
  \vspace{.55em}
  {\large\manuscriptauthor\par}
  \vspace{.4em}
  \linespread{1}\footnotesize\color{slate}
  Alfréd Rényi Institute of Mathematics, Budapest, Hungary\par
  Institute of Mathematics, Faculty of Science, ELTE Eötvös Loránd University, Budapest, Hungary\par
\endgroup
\begingroup
  \renewcommand*{\thefootnote}{}
  \makeatletter
  \long\def\@makefntext#1{\noindent#1}
  \makeatother
  \footnotetext{Endre Csóka was supported by Hungary's National Research, Development
    and Innovation Office through Élvonal grant KKP~138270.}
\endgroup
\vspace{.7em}
\begin{list}{}{\leftmargin=0pt\rightmargin=0pt\topsep=0pt\parsep=0pt\linespread{1}}
\item\small
\textbf{Abstract.}
A stationary recursion on a rooted tree is endogenous if its innovations
determine the root value. We characterize the weak closure of the endogenous
laws of random coordinatewise monotone maps with \(d\) inputs and a uniform
stationary marginal. The criterion requires a scale on each finite union of
closed intervals inside \((0,1)\). The scale is the distribution function
of a probability supported there. For some \(s\in[1,2]\), the expected
\(s\)-power costs of changing one input at a time must sum to at most
the input cost within each component. Both the scale and the exponent may
depend on the domain. We give an equivalent linear test using two random
thresholds and recover an exponent from their concentration near the diagonal.
Approximation is equivalent to endogeny after every positive rate of
independent resampling at vertices. A positive critical rate is attained.
For normalized Gaussian addition the critical rate is zero, while for
stationary finite-grid approximations it tends to \(1-1/\sqrt d\).
\par\smallskip\noindent
The author formulated the conjecture and developed the central idea of the proof. ChatGPT was then used to turn this idea into a complete proof and to draft the paper.
\end{list}
\vspace{.25em}
\section{Introduction}\label{sec:intro}

A message travels from the leaves of a tree towards the root. At each
vertex a random function of the incoming messages produces the outgoing
one. Start the leaves in a stationary distribution. How much of the
randomness at the leaves can still be detected at the root when the
depth tends to infinity?

Consider \(d\ge 2\) independent standard normal inputs. The deterministic
rule
\[
             (x_1,\ldots,x_d)\longmapsto
                    -\frac{x_1+\cdots+x_d}{\sqrt d}
\]
preserves their common distribution. The root keeps all its variance at
every depth. If, independently at each vertex, we replace this rule by a
fresh normal value with probability \(p>0\), the mean square difference
between two copies using the same innovations contracts by the factor
\(1-p\) per generation. Thus a rule can retain complete dependence on
the boundary and still be a limit of rules that forget it.

We ask which monotone rules admit such an approximation. Our answer
uses the cost of changing a \emph{single} input in a \emph{single} update.
The choice of units matters. The normal coordinate in the example gives
a quadratic cost, whereas a moving jump may force a linear one. The
scale may have flat pieces or jumps of its own. Both the scale and the
power of the cost may have to depend on the part of the state space
under examination.

\subsection{Rules, stationarity and endogeny}\label{sec:setup}
Write \(\Leb\) for Lebesgue probability measure on \([0,1]\).
Fix an integer \(d\ge1\). Let \(F\) have law \(\theta\) on the space
\(\M_d\) of coordinatewise monotone maps
\([0,1]^d\longrightarrow[0,1]\), identified up to \(\Leb^d\)-null sets.
For each realization of \(F\), each coordinate has a fixed direction of
monotonicity. The direction may depend on \(F\) and on the coordinate,
and we allow flat pieces. There is no symmetry requirement. We impose
\begin{equation}\label{eq:stat}
   F(\U)\sim\Leb,\qquad
   \U=(U_1,\ldots,U_d)\sim\Leb^d,\qquad \U\ \text{independent of }F .
\end{equation}
This is an averaged condition on the rule law.

Place independent copies \(F_v\) of \(F\) on the vertices of the ordered
rooted \(d\)-ary tree. The stationary recursive tree process satisfies
\begin{equation}\label{eq:rtp}
                   X_v=F_v(X_{v1},\ldots,X_{vd}).
\end{equation}
At each depth the variables there are independent uniforms, independent
of the rules at smaller depths. These requirements specify consistent
finite-depth laws by \eqref{eq:stat}. The process is \emph{endogenous} if
\(X_\varnothing\) is measurable with respect to the entire family
\((F_v)_v\), up to null events. We also call the rule law endogenous.
An innovation may contain extra marks used to sample \(F_v\). Conditional
on the rules through any finite depth, these marks give no further
information about the root. Martingale convergence gives the same conclusion
for the whole tree.

We give \(\M_d\) the \(L^1(\Leb^d)\) metric and its probability laws the
weak topology. Let \(\EE_d\) denote the endogenous laws satisfying
\eqref{eq:stat}. Throughout, approximation allows the innovation space
to change. For \(0\le b\le1\), put
\begin{equation}\label{eq:refresh}
                 \thb=b\theta+(1-b)\theta_{\rm c},
   \qquad \theta_{\rm c}=\Law(\xx\mapsto V),\qquad V\sim\Leb .
\end{equation}
Here \(b\) is the retention probability. In two copies of the process
both the decision and the fresh value are shared at a vertex.

\subsection{The local inequality}
For \(1\le i\le d\), write \(F_i(x)=F(U_1,\ldots,U_{i-1},x,U_{i+1},\ldots,U_d)\).
Evaluations at \(x\) and \(y\) use the same rule and the same other inputs.
Let \(\JJ\) consist of all nonempty finite unions \(J\) of nondegenerate
closed intervals contained in \((0,1)\). We merge touching intervals.
Write \(D=J^\circ\) and
\[
 \Omega_J=\{(x,y):x<y,\ x\text{ and }y\text{ belong to one component of }D\}.
\]
For a probability \(\mu\in\PP(J)\) supported on \(J\), write \(g_\mu(x)=\mu([0,x))\).

\begin{definition}\label{def:scale}
A \emph{local scale} on \(J\) is a pair \(s\in[1,2]\), \(\mu\in\PP(J)\)
satisfying
\begin{equation}\label{eq:local}
 \boxed{\quad
   \sum_{i=1}^{d}\E\,\ab{g_\mu(F_i(x))-g_\mu(F_i(y))}^{s}
                   \ \le\ \ab{g_\mu(x)-g_\mu(y)}^{s} .\quad}
\end{equation}
The inequality must hold for Lebesgue almost every \((x,y)\in\Omega_J\).
\end{definition}

One pair \((s,\mu)\) must work on all components of a given \(J\).
The outputs can land anywhere in \([0,1]\). The measure \(\mu\) may
charge endpoints and may give some components zero mass. For a symmetric
rule the sum is \(d\) times a single term. In particular the binary case
has coefficient two.

\begin{theorem}[Local scales]\label{th:main}
For every law \(\theta\) satisfying \eqref{eq:stat} on \(\M_d\), the
following statements are equivalent.
\begin{enumerate}
\item\label{it:closure} \(\theta\in\overline{\EE_d}\).
\item\label{it:refresh} The law \(\thb\) is endogenous for every \(0<b<1\).
\item\label{it:all} Every \(J\in\JJ\) admits a local scale.
\item\label{it:rat} Every \(J\in\JJ\) with rational endpoints admits a local scale.
\end{enumerate}
\end{theorem}

The explicit approximants \(\thb\) as \(b\uparrow1\) preserve any
coordinate symmetries and prescribed monotonicity directions of the
original rule. The equivalence thus holds within these classes as well.
We place no bound on the number of possible innovations.

\subsection{Two random thresholds}
One can eliminate the search over \(s\) from a feasibility test for a fixed
rule law. Write \(I(u,v)=(\min(u,v),\max(u,v))\), interpreted as empty
when \(u=v\). For a symmetric probability measure \(\nu\) on \(J^2\), set
\[
        d_\nu(u,v)=\nu\big(I(u,v)^2\big).
\]
This is the probability that a change from \(u\) to \(v\) crosses both
thresholds of a pair sampled from \(\nu\). For \(n\ge1\), let
\begin{equation}\label{eq:mn}
 m_n(\nu)=\inf_{\mathcal I}\sum_{B\in\mathcal I}\nu(B^2),
\end{equation}
where \(\mathcal I\) ranges over partitions of \([0,1]\) into \(n\)
intervals of positive length. Each interior division point belongs to
the cell on its right.

\begin{theorem}[Two-threshold criterion]\label{th:linear}
Fix \(J\in\JJ\). A local scale exists on \(J\) if and only if a symmetric
\(\nu\in\PP(J^2)\) satisfies
\begin{align}
  \sum_{i=1}^{d}\E\,d_\nu(F_i(x),F_i(y))&\le d_\nu(x,y)
                &&\text{for a.e. }(x,y)\in\Omega_J, \label{eq:two}\\
  \sum_{B\in\mathcal I}\nu(B^2)&\ge 1/n
                &&\text{for every such partition into }n\text{ cells}.
                                                        \label{eq:part}
\end{align}
Given a feasible \(\nu\), a valid exponent is
\begin{equation}\label{eq:sfromnu}
               s=1+\liminf_{n\to\infty}
                         \frac{-\log m_n(\nu)}{\log n}.
\end{equation}
\end{theorem}

For fixed \(\theta\), both families of constraints are linear in \(\nu\).
One can use a countable family by averaging \eqref{eq:two} on rational
rectangles inside \(\Omega_J\) and taking rational division points in
\eqref{eq:part}. Lebesgue differentiation gives the first assertion.
For the second, approach each internal division point from the left to
keep the specified convention at atoms. For fixed \((s,\mu)\), the
original inequality \eqref{eq:local} is linear in \(\theta\). Joint
optimization of \(\theta\) and \(\nu\) still involves their product.

\subsection{Background and proof strategy}
Aldous and Bandyopadhyay \cite[Theorem~11]{AB} related endogeny to
bivariate uniqueness and to the decay of discrepancies between independent
boundary conditions. Mach, Sturm and Swart \cite[Theorems~1 and~5]{MSS}
removed the continuity assumption in the uniqueness criterion and
developed a recursion for conditional laws. For finite state spaces,
Warren \cite[Theorem~1]{Warren} studied the two-point transition obtained
by changing one child, using the Perron root of its restriction off the
diagonal. Related criteria using pivotal vertices occur in the analysis
of tree automata by Johnson, Podder and Skerman
\cite[Theorems~1.7 and~1.8]{JPS}. Kleptsyn and Triestino \cite{KT}
used truncations of recursive equations to prove endogeny in several
continuous models.

Two features distinguish the approximation problem. Discrepancies
can occur at many lengths and can accumulate near the ends of the
intervals of disagreement. \secref{sec:couple} uses separation to
derive a two-threshold law from endogenous approximation. To recover
a scale, Sections~\ref{sec:cuts} and~\ref{sec:exponent} compare crossings
of short intervals in a new coordinate. For sufficiency,
\secref{sec:return} shows that a surviving discrepancy after resampling
forces inverse thresholds back into a compact set. A second-moment
bound for this return rules out all exponents on one rational domain.
\secref{sec:endpoint} studies equality in the variance bound.
Sections~\ref{sec:sharp}--\ref{sec:extensions} give applications.

\section{Coupled trees and separation}\label{sec:couple}

\subsection{Maps and their representatives}
The space \(\M_d\) is compact. For a fixed sign pattern, reflect coordinates
to make all signs positive. The lower and upper corner approximations
on a grid of mesh \(1/N\) differ in \(L^1\) by at most \(d/N\), by
telescoping along each coordinate. This gives total boundedness.
An \(L^1\)-convergent sequence has an almost everywhere convergent
subsequence, whose pointwise upper limit is a monotone representative
of the limit. Taking a finite union handles all sign patterns.

Choose the first admissible sign pattern in a fixed ordering of these
closed classes. For a jointly measurable representative take the upper
limit of averages on cubes of side \(2h\) centered at the evaluation
point, clipping each center coordinate to \([h,1-h]\), as \(h\) decreases
to zero through a sequence. Averaging preserves monotonicity, and
differentiation recovers the \(L^1\) class. Stationarity is closed since
\(F\mapsto\int\psi(F(\xx))\dd\xx\) is continuous for continuous \(\psi\).

\subsection{A pair updated in one or all coordinates}
Let \(P\) be a coupling of \(\Leb\) with itself. For independent
\((X_i,X_i')\sim P\), also independent of \(F\), let
\[
  TP=\Law\big(F(X_1,\ldots,X_d),F(X_1',\ldots,X_d')\big).
\]
Write \(K_iP=\Law(F_i(X),F_i(X'))\) for the update of one independent
pair \((X,X')\sim P\), keeping the other \(d-1\) inputs identical and
uniform. Put \(K=d^{-1}\sum_i K_i\). Unlike \(T\), the map \(K\)
acts linearly on finite measures. For a bounded Borel function \(g\) set
\[
            D_g(P)=\int (g(x)-g(y))^2\dd P(x,y).
\]
Denote the diagonal coupling by \(\Delta\), the independent one by
\(\Pi\), and by \(\CC\) the couplings that are mixtures of identical
product laws. Thus \(P\in\CC\) if \(P=\E[\lambda\otimes\lambda]\) for
a random probability \(\lambda\) with \(\E\lambda=\Leb\).

\begin{lemma}[Two copies]\label{lem:coupling}
There is a \(P_*\in\CC\) with \(TP_*=P_*\) obtained from two independent
copies of the root conditional on the innovations. Endogeny is equivalent
to \(P_*=\Delta\). If the rule is endogenous then
\(D_{\id}(T^n Q)\to0\) for every coupling \(Q\) of \(\Leb\) with itself.
Moreover \(T\CC\subseteq\CC\) and for \(P\in\CC\),
\begin{equation}\label{eq:var}
      D_g(K_iP)\ \le\ D_g(TP)\ \le\ \sum_{j=1}^d D_g(K_jP)
                              = d D_g(KP).
\end{equation}
\end{lemma}

\begin{proof}
Let \(\mathcal F_n\) record the innovations above depth \(n\), and
\(\mathcal F_\infty=\bigvee_n\mathcal F_n\). The conditional law of the
root given \(\mathcal F_\infty\) serves as the random measure defining
\(P_*\). The subtrees are independent, so drawing two roots given these
innovations gives the fixed point equation. The expected conditional
variance of the root is \(D_{\id}(P_*)/2\), which proves the equivalence.
For a coupled boundary with independent pairs of law \(Q\), the two
root marginals conditional on \(\mathcal F_n\) are the same. Centering
both variables at their common conditional mean gives
\[
 D_{\id}(T^nQ)\le 4\E\Var(X_\varnothing\mid\mathcal F_n).
\]
The right side tends to zero under endogeny by martingale convergence.

For \(P\in\CC\), condition on \(F\) and on independent directing
measures \(\lambda_1,\ldots,\lambda_d\) for the input pairs. The two
input vectors are then independent draws
from \(\bigotimes_i\lambda_i\). This proves invariance of \(\CC\).
The full cost is twice the conditional variance of \(g(F(\mathbf X))\),
averaged over the conditioning variables. The single-coordinate cost
is twice the corresponding expected variance with all other inputs
held fixed. The lower bound follows from total variance, the upper
bound from variance tensorization \cite{Steele}. Indeed, in the Doob
decomposition revealing the inputs in order, the \(i\)-th difference
is the conditional expectation, given the first \(i\) inputs, of the
function minus its average over input \(i\). Jensen's inequality and
orthogonality give the stated sum.
\end{proof}

\subsection{One common expanding pair}
For \(P,Q\in\CC\) write \(P\preceq Q\) if \(D_g(P)\le D_g(Q)\) for
every continuous nondecreasing \(g\). Approximation in \(L^2(\Leb)\)
extends this to bounded monotone functions of either sign of monotonicity,
because the marginals are fixed.

\begin{lemma}\label{lem:expansion}
The update \(T\) preserves \(\preceq\) on \(\CC\). If a symmetric
coupling \(P\ne\Delta\) and \(a>1\) satisfy
\begin{equation}\label{eq:expansion}
               d D_g(KP)\ge aD_g(P)
    \quad\text{for every continuous nondecreasing }g,
\end{equation}
then \(\theta\) is not endogenous.
\end{lemma}

\begin{proof}
Replace the child couplings one after another. When replacing child \(i\),
condition on \(F\) and on the directing measures of the other children.
The conditional mean
\[
 h(x)=\int g(F(y_1,\ldots,y_{i-1},x,y_{i+1},\ldots,y_d))
                              \prod_{j\ne i}\dd\lambda_j(y_j)
\]
is monotone. The change in the output cost is the change in \(D_h\)
for child \(i\), averaged over the conditioning variables. Indeed,
the marginal second moments stay fixed and the cross term is the
expectation of \(h(X_i)h(X'_i)\). This proves order preservation. It
explains why the direction in coordinate \(i\) is fixed when the
other input values vary.

For \(0<t\le1/2\), let \(Q=(1-t)\Delta+tP\). This coupling belongs to
\(\CC\) even if \(P\) does not. Drawing twice from the empirical measure
\((\delta_X+\delta_{X'})/2\) of a symmetric \(P\)-pair gives
\((\Delta+P)/2\), which we may mix with \(\Delta\). Keeping just the
events where exactly one child uses \(P\), we have
\[
     D_g(TQ)\ge t(1-t)^{d-1} dD_g(KP)
                 \ge a(1-t)^{d-1} D_g(Q).
\]
For \(t>0\) sufficiently small this implies \(Q\preceq TQ\). Hence
\(D_{\id}(T^nQ)\ge D_{\id}(Q)>0\) at all depths, contradicting
endogeny by \lemref{lem:coupling}.
\end{proof}

\subsection{Separation on a fixed domain}
For a finite measure \(R\) on pairs set
\[
 C_R(z,t)=R\{(x,y): z,t\in I(x,y)\}.
\]
If its marginals have bounded densities, \(C_R\) is Lipschitz. Moving
one threshold changes the event only if an endpoint lies in the interval
swept out by that threshold. For continuous nondecreasing \(g\) with
increment measure \(m_g\),
\begin{equation}\label{eq:crossing}
                 D_g(R)=\iint C_R(z,t)\dd m_g(z)\dd m_g(t).
\end{equation}
This identity expresses the square of an increment as a double crossing.

\begin{proposition}\label{prop:necessary}
If \(\theta\in\overline{\EE_d}\), then on every \(J\in\JJ\) the
constraints \eqref{eq:two}--\eqref{eq:part} admit a solution. In fact
one can choose a mixture of \(\mu\otimes\mu\) with \(\mu\in\PP(J)\).
\end{proposition}

\begin{proof}
Let \(\mathcal A_J\) be the compact convex set of such mixtures.
Compactness follows by taking probability measures on \(\PP(J)\)
and integrating the continuous map \(\mu\mapsto\mu\otimes\mu\).
Every member satisfies \eqref{eq:part}, by \(\sum_B\mu(B)^2\ge1/n\).

For each open rational rectangle with closure in \(\Omega_J\), take
\(R\) to be its uniform probability law symmetrized by swapping the
coordinates. Both \(R\) and \(KR\) have bounded marginal densities.
For \(KR\) this follows by bounding the density of the changed input
and using \eqref{eq:stat}. Thus
\[
                        L_R=d C_{KR}-C_R
\]
is continuous on \(J^2\). By Fubini and differentiation,
\eqref{eq:two} is exactly \(\int L_R\dd\nu\le0\) for all these \(R\).

Suppose first that \(\theta\) is endogenous and no member of
\(\mathcal A_J\) satisfies these tests. By compactness, finitely many
tests already have no common solution. The vectors of their integrals
over \(\mathcal A_J\) form a compact convex set disjoint from the closed
negative orthant. Strict separation gives nonnegative weights summing
to one and a positive gap \(\delta\). Using the same convex combination
of the rectangle laws, now called \(R\), yields
\begin{equation}\label{eq:gap}
       \iint L_R(z,t)\dd\mu(z)\dd\mu(t)\ge\delta
                       \qquad(\mu\in\PP(J)).
\end{equation}
Every input interval under \(R\) lies in \(J\). In \eqref{eq:crossing}
we may therefore restrict \(m_g\) to \(J\) on the input side, and doing
so gives a lower bound on the output side. By homogeneity of
\eqref{eq:gap},
\[
        dD_g(KR)-D_g(R)\ \ge\ \delta\,m_g(J)^2
                              \ \ge\ \delta D_g(R).
\]
Scale \(R\) by a positive constant small enough that its common marginal
is dominated by \(\Leb\), and place the missing marginal on the diagonal.
Neither the diagonal mass nor its image contributes to the cost.
This gives a nondiagonal coupling satisfying \eqref{eq:expansion},
contrary to \lemref{lem:expansion}.

Finally, take \(\theta_j\in\EE_d\) with \(\theta_j\Rightarrow\theta\). Couple the random
maps with expected \(L^1\) distance tending to zero, using weak convergence
on the compact metric space \(\M_d\). For each \(R\) the output endpoints
then converge in probability and have uniformly bounded densities.
Thus the crossing probabilities converge pointwise and are equi-Lipschitz,
so \(L_R\) converges uniformly on \(J^2\). Any subsequential weak limit
of the feasible mixtures belongs to \(\mathcal A_J\) and passes all tests.
\end{proof}

\section{Inverse thresholds and the fixed-exponent alternative}\label{sec:cuts}

\subsection{Transporting a threshold}
Choose \(i\) uniformly from \(\{1,\ldots,d\}\). Denote the mark
\((i,F,\U_{-i})\) by \(\omega\), its law by \(\beta\), and the
corresponding one-variable map by \(f_\omega=F_i\).
Thus the left side in \eqref{eq:local} is \(d\) times an expectation
over \(\omega\).
For \(z\in[0,1]\), let \(c_z=c_z(\omega)\) be the cut of
\(\{x:f_\omega(x)>z\}\). More precisely,
\begin{equation}\label{eq:cut}
 c_z=
 \begin{cases}
  \Leb\{x:f_\omega(x)>z\},   & f_\omega\text{ nonincreasing},\\
  1-\Leb\{x:f_\omega(x)>z\}, & f_\omega\text{ nondecreasing}.
 \end{cases}
\end{equation}
Use the chosen coordinate sign for a constant slice. For fixed
\(\omega\), the map \(z\mapsto c_z\) is monotone. Nested level sets
and \eqref{eq:stat} give the important identity
\begin{equation}\label{eq:isometry}
      \E_\beta\,\ab{c_z-c_t}=\ab{z-t}.
\end{equation}
In fact the identity holds for each choice of coordinate before
averaging over \(i\). In particular
\(Lh(z)=\E_\beta h(c_z)\) takes Lipschitz functions to Lipschitz functions
with no increase in the Lipschitz constant.

\begin{figure}[!htbp]
\centering
\begin{tikzpicture}[x=1.00cm,y=.94cm,>=Latex,every node/.style={font=\small}]
\foreach \p in {0,7.40}{
 \begin{scope}[xshift=\p cm]
 \draw[slate!75,thin,->] (0,0)--(5.96,0);
 \draw[slate!75,thin,->] (0,0)--(0,3.01);
 \draw[slate!70,densely dashed] (0,.87) node[left,slate] {\(z\)}--(5.58,.87);
 \draw[slate!70,densely dashed] (0,2.1) node[left,slate] {\(t\)}--(5.58,2.1);
 \draw[earth,line width=1.2pt] (1,0)--(4.87,0);
 \foreach \x/\w in {1/x,4.87/y}{
    \draw[earth,fill=white,line width=.9pt] (\x,0) circle (1.75pt);
    \node[below=1.6pt,earth] at (\x,0) {\(\w\)};
 }
 \end{scope}
}
\draw[pine,line width=1.25pt] (.08,2.7)--(1,2.55)--(1.95,2.1)--(2.40,1.52)--(3.83,.87)--(4.87,.50)--(5.55,.29);
\foreach \x/\y/\s in {1.95/2.1/t,3.83/.87/z}{
 \draw[pine,densely dotted,thick](\x,0)--(\x,\y);
 \fill[pine](\x,\y) circle(1.75pt);
 \fill[pine](\x,0) circle(1.65pt);
 \node[below=1.6pt,pine] at (\x,0) {\(c_{\s}\)};
}
\begin{scope}[xshift=7.40cm]
\draw[pine,line width=1.25pt] (.08,2.74)--(1,2.55)--(2.85,2.38);
\draw[pine,line width=1.25pt] (2.85,.68)--(4.87,.43)--(5.55,.28);
\draw[pine,densely dotted,thick] (2.85,0)--(2.85,2.38);
\draw[pine,fill=white,thick] (2.85,2.38) circle(2pt);
\fill[pine](2.85,.68) circle(2pt);
\fill[pine](2.85,0) circle(1.65pt);
\node[below=1.6pt,pine] at (2.85,0) {\(c_t=c_z\)};
\end{scope}
\end{tikzpicture}
\caption{A decreasing slice crosses both output levels between \(x\)
and \(y\) precisely when their inverse cuts lie between the inputs,
up to endpoint conventions. A jump can send an entire interval of
levels to a single cut.}\label{fig:cuts}
\end{figure}
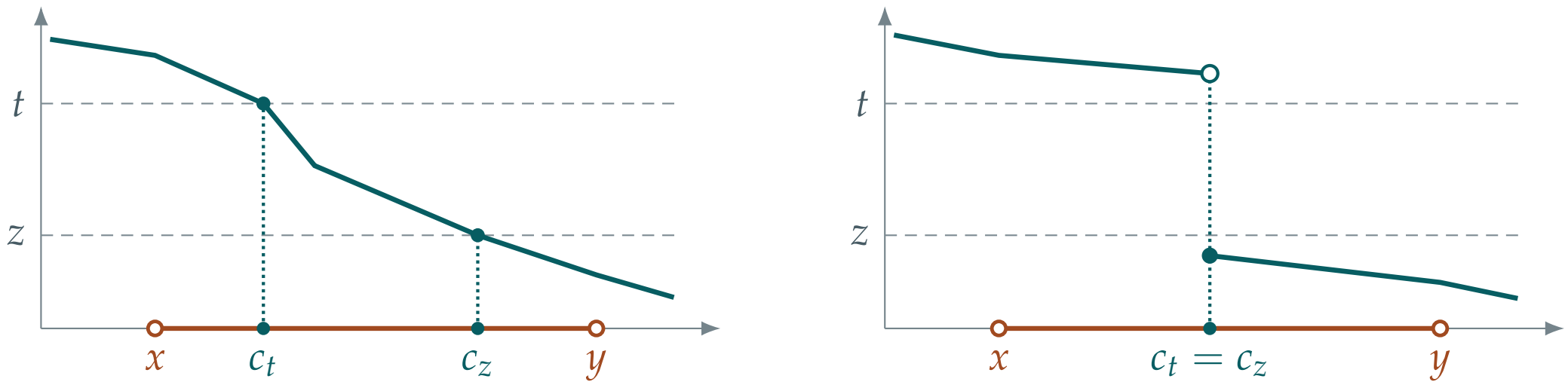

For a finite positive measure \(\mu\), let
\(M_\omega\mu=(z\mapsto c_z(\omega))_\#\mu\) be its image under the cut map.
Then
\begin{equation}\label{eq:push}
  (M_\omega\mu)(I(x,y))=\ab{g_\mu(f_\omega(x))-g_\mu(f_\omega(y))}
\end{equation}
almost surely for a.e. \(x,y\). It also holds for any input pair with uniform marginals
whose joint law is independent of the mark. Indeed, for each fixed
\(z\), an input endpoint hits the cut with probability zero, and an
output endpoint equals \(z\) with probability zero by \eqref{eq:stat}.
The level-set test in Figure~\ref{fig:cuts} and Fubini with respect to
\(\mu\) give the identity, even when \(\mu\) has atoms.

\subsection{The measure form of a local scale}
Write \(\mu h=\int h\dd\mu\). For a real random variable \(Y\) on the
mark space let \(\norm{Y}_s=(\E_\beta\ab{Y}^s)^{1/s}\).

\begin{lemma}\label{lem:measure}
For given \(J,s,\mu\), inequality \eqref{eq:local} is equivalent to
\begin{equation}\label{eq:measure}
      d^{1/s}\norm{(M_\omega\mu)h}_s\le\mu h
\end{equation}
for every nonnegative bounded Borel function \(h\) vanishing off \(D\).
It suffices to test nonnegative Lipschitz functions supported on compact
subsets of \(D\). Moreover, for every \(z\in\supp\mu\),
\begin{equation}\label{eq:support}
     \Prob_\beta\{c_z\in D\setminus\supp\mu\}=0 .
\end{equation}
\end{lemma}

\begin{proof}
Using \eqref{eq:push}, first take indicators of open intervals with good
endpoints in one component. The exceptional set of endpoint pairs is
null. Every open interval inside \(D\) is the union of an increasing
sequence of such intervals, so monotone convergence applies. Starting
with the Lipschitz tests gives the same interval inequalities by
approximation from below. For an open subset of \(D\), sum over its
components and use Minkowski's inequality. Outer regularity of \(\mu\)
then gives the bound for every Borel subset of \(D\). Positive simple
functions and monotone convergence prove \eqref{eq:measure}. The converse
uses \eqref{eq:push} and the fact that \(\mu\) has at most countably many
atoms.

For the support claim take \(h\) to be the distance to the complement
of \(D\setminus\supp\mu\) in \([0,1]\). Then \(\mu h=0\), hence
\(\mu(Lh)=0\). By \eqref{eq:isometry} the nonnegative function \(Lh\) is
continuous, so it vanishes throughout \(\supp\mu\).
\end{proof}

We will use an iterated form of \eqref{eq:measure}. With independent
marks \(\omega_1,\ldots,\omega_n\), write \(z_0=z\) and
\begin{equation}\label{eq:chain}
                  z_j=c_{z_{j-1}}(\omega_j).
\end{equation}
All starting thresholds use the \emph{same} marks. For \(h\) as in
\lemref{lem:measure},
\begin{equation}\label{eq:path}
 d^n\E\left[\left(\int h(z_n)
             \prod_{j=1}^{n-1}\ind_D(z_j)\dd\mu(z)\right)^s\right]
                         \le(\mu h)^s .
\end{equation}
To prove \eqref{eq:path}, freeze all marks except the first and apply
\eqref{eq:measure} to the remaining path function multiplied by
\(\ind_D\). Continue with the next mark until no step remains.

\subsection{What the inequality says about derivatives}
The measure form explains a difference between the linear and
superlinear costs. No regularity is required for the following result.

\begin{proposition}\label{prop:derivative}
For \(1<s\le2\), the local inequality is equivalent to the existence
of a nonnegative measurable \(k\) such that, on \(D\),
\begin{equation}\label{eq:densityscale}
   M_\omega\mu(\dd x)=k(x,\omega)\mu(\dd x)
     \quad\text{for a.e. }\omega,\qquad
   d\E_\beta k(x,\omega)^s\le1
     \quad\text{for }\mu\text{-a.e. }x .
\end{equation}
At \(s=1\) the exact condition is the averaged domination
\(d\E_\beta M_\omega\mu\le\mu\) on \(D\).
\end{proposition}

\begin{proof}
The converse follows from Minkowski's inequality, and the assertion
at \(s=1\) follows directly from \eqref{eq:measure}. For \(s>1\), let
\(q=s/(s-1)\) and form the measure
\(\Gamma(\dd x,\dd\omega)=(M_\omega\mu)(\dd x)\beta(\dd\omega)\) on
the product of \(D\) and the mark space. For a Borel \(A\subset D\)
and a rectangular simple function \(w=\sum_l\ind_{A_l}(x)b_l(\omega)\)
with disjoint \(A_l\subset A\), \eqref{eq:measure} and H\"older give
\[
  \int |w|\dd\Gamma
    \le d^{-1/s}\sum_l\mu(A_l)\norm{b_l}_q
    \le \big(\mu(A)/d\big)^{1/s}\norm{w}_{L^q(\mu\otimes\beta)} .
\]
Taking \(A=D\), density and \(L^q\) duality give a density \(k\) of
\(\Gamma\) with respect to \(\mu\otimes\beta\). Equality of the
conditional measures follows by testing a countable generating family
of intervals. Applying the same bound on each \(A\) yields
\(\int_A \E_\beta k^s\dd\mu\le\mu(A)/d\), as claimed.
\end{proof}

If \(g_\mu\) is locally absolutely continuous on \(D\), then for
\(s>1\) the criterion is equivalent to local absolute continuity of
\(g_\mu\circ f_\omega\) there for almost every mark together with
\begin{equation}\label{eq:smooth}
      d\E_\beta\big|(g_\mu\circ f_\omega)'(x)\big|^s
                      \le |g_\mu'(x)|^s\qquad\text{for a.e. }x\in D .
\end{equation}
Indeed, by \eqref{eq:push} the variation measure of each monotone
composition on \(D\) is \(M_\omega\mu\) there, for almost every mark.
Thus \eqref{eq:densityscale} gives the claimed absolute continuity and
derivative bound. Conversely, integrate the derivatives and apply
Minkowski. A derivative bound alone would miss jump and singular
continuous variation. For \(s=1\), even a random jump can have an
absolutely continuous average variation measure.

\subsection{A strict alternative}
Let \(q\) be conjugate to \(s\), with \(q=\infty\) for \(s=1\).
We use tests of the form
\begin{equation}\label{eq:tests}
 v(x)=\sum_{l=1}^m h_l(x),\qquad
 W(x,\omega)=\sum_{l=1}^m h_l(x)b_l(\omega),\qquad
 d^{1/q}\norm{b_l}_q\le1 .
\end{equation}
Each \(h_l\) is nonnegative, Lipschitz and compactly supported in \(D\).
The \(b_l\) are nonnegative, bounded and measurable. In particular
\(W\le C v\) for a finite constant, \(W\) is uniformly Lipschitz in
\(x\), and \(d^{1/q}\norm{W(x,\cdot)}_q\le v(x)\). Define
\[
                        AW(z)=d\E_\beta W(c_z,\omega).
\]
The same \(\omega\) determines the evaluation point and the test value.
By \eqref{eq:isometry} this function is Lipschitz.

\begin{lemma}[Fixed exponent]\label{lem:alt}
For given \(J\) and \(s\), exactly one of the following holds.
\begin{enumerate}
\item Some \(\mu\in\PP(J)\) satisfies \eqref{eq:local} at exponent \(s\).
\item There is a test \eqref{eq:tests} with \(AW(z)>v(z)\) for every \(z\in J\).
\end{enumerate}
\end{lemma}

\begin{proof}
For fixed \(\mu\), the inequalities \(\mu(AW)\le\mu v\) for all tests
are equivalent to \eqref{eq:measure}. Indeed, use first one summand,
apply Fubini, and take the supremum of
\(d\E_\beta[b_l(M_\omega\mu)h_l]\) over the indicated \(b_l\).
By \(L^s\) duality this gives \(d^{1/s}\norm{(M_\omega\mu)h_l}_s\).
Bounded nonnegative multipliers suffice, including for \(s=1\).
If no \(\mu\) works, compactness of \(\PP(J)\) gives a finite list of
incompatible tests. Separation from the negative orthant, as in
\prref{prop:necessary}, produces a convex combination with strictly
positive integral against every \(\mu\in\PP(J)\). Such a combination
is itself of the form \eqref{eq:tests}. Test against each point mass.
\end{proof}

\section{Recovering an exponent from two thresholds}\label{sec:exponent}

We prove \thref{th:linear} on a single, fixed \(J\). The forward
direction describes the two thresholds explicitly. In the converse,
the relevant quantity is how often the thresholds are very close
after an increasing change of coordinate.

\subsection{From a scale to a pair}
Suppose \(\mu,s\) satisfy \eqref{eq:local}. For \(s=1\) take the same
sample from \(\mu\) twice, and for \(s=2\) take two independent samples.
For \(1<s<2\), draw \(0<u<v<1\) with density
\[
                        s(s-1)(v-u)^{s-2}.
\]
Apply the quantile of \(\mu\) to each coordinate and randomize their
order by a fair coin. The mass of the triangle over any interval of
length \(a\) is \(a^s\), by direct integration. As quantile preimages
of intervals are intervals up to null sets, in all three cases the
resulting law \(\nu\) satisfies
\begin{equation}\label{eq:triangle}
                    \nu(B^2)=\mu(B)^s
                         \qquad\text{for every interval }B .
\end{equation}
Thus \eqref{eq:local} gives \eqref{eq:two}, since input and output
endpoints almost surely avoid the atoms under uniform sampling.
Also \(\sum_B\mu(B)^s\ge n^{1-s}\ge 1/n\), proving \eqref{eq:part}.

If \(\mu\) is atomless, equal-mass cells give \(m_n(\nu)=n^{1-s}\),
so \eqref{eq:sfromnu} recovers \(s\) exactly. An atom of mass \(a>0\)
gives \(m_n(\nu)\ge a^s\) for all \(n\), and the formula then selects
the first power, possibly with a different scale measure.

\subsection{Concentration in a new coordinate}
For the rest of this section suppose \(\nu\) satisfies \eqref{eq:two}
and \eqref{eq:part}, and put
\[
         \alpha=\liminf_{n\to\infty}\frac{-\log m_n(\nu)}{\log n},
                       \qquad s=1+\alpha .
\]
Thus \(0\le\alpha\le1\). Given an integrable density \(\rho\ge1\)
on \([0,1]\), define
\[
  L_\rho(z,t)=\left|\int_z^t \rho(x)\dd x\right|,
       \qquad B_\rho(h)=\nu\{(z,t): L_\rho(z,t)\le h\}.
\]
We will need to enlarge \(\rho\) during the proof. The following
choice makes the exponent insensitive to any such enlargement.

\begin{lemma}\label{lem:concentration}
There is an integrable \(\sigma\ge1\) such that every integrable
\(\rho\ge\sigma\) satisfies
\begin{equation}\label{eq:liminf}
               \liminf_{h\downarrow0}\frac{\log B_\rho(h)}{\log h}=\alpha.
\end{equation}
\end{lemma}

\begin{proof}
A partition into \(n\) intervals of equal \(\rho\)-mass gives
\(B_\rho(\norm{\rho}_1/n)\ge m_n(\nu)\), proving the upper bound
on the liminf. In particular every \(B_\rho(h)\) is positive.

For \(n_j=2^j\), \(j\ge1\), choose a partition with same-cell probability
at most \(2m_{n_j}(\nu)\). Immediately to the left of each of its internal
division points \(t\), take a short interval \([t-\ell,t)\) contained
in the cell on the left. Choose it short enough that the probability
of either threshold lying there is at most \(m_{n_j}(\nu)/n_j\).
This is possible even at an atom at \(t\), because \(t\) is excluded.
Put mass \(1/n_j\) uniformly on each of these short intervals and denote
the resulting density by \(\sigma_j\). Then
\[
                     \sigma=1+\sum_{j\ge1}j^{-2}\sigma_j
\]
is integrable. If the thresholds lie in different cells and avoid all
the short intervals at level \(j\), the interval between them contains
one complete short interval up to endpoints. Consequently
\[
   B_\rho\big(1/(2j^2 n_j)\big)\le3m_{n_j}(\nu)
                                      \qquad(\rho\ge\sigma).
\]
Refinement makes \(m_n\) nonincreasing, so the liminf defining
\(\alpha\) is unchanged along powers of two. Consecutive values of
\(\log(2j^2 n_j)\) have ratio tending to one. Monotonicity of \(B_\rho\)
between the displayed scales gives the lower bound in \eqref{eq:liminf}.
\end{proof}

\subsection{Finite choices of length}
Assume, towards a contradiction, that no scale exists for the exponent
\(s=1+\alpha\). We turn the strict alternative into finitely many
multipliers \(\ell_j\) of a small length \(h\). The weights \(\gamma_j\)
will compensate for this change in length when we integrate in \(h\).

\begin{lemma}\label{lem:lengths}
There are a nonnegative Lipschitz function \(v\) compactly supported
in \(D\), a number \(\delta>0\), and finitely many
\(\ell_j,\gamma_j>0\) and nonnegative measurable functions
\(\chi_j(x,\omega)\), uniformly Lipschitz in \(x\), such that
\begin{align}
  &\sum_j\chi_j(x,\omega)\le1,\qquad \gamma_j\ell_j^{\,s}<1,
                                                        \label{eq:ell}\\
  &d\E_\beta\sum_j\gamma_j\chi_j(x,\omega)\le1-\delta
                                        &&(x\in[0,1]),\label{eq:mass}\\
  &d\E_\beta\sum_j\ell_j\gamma_j\chi_j(c_z,\omega)v(c_z)
                      \ge v(z)+4\delta &&(z\in J).\label{eq:gain}
\end{align}
\end{lemma}

\begin{proof}
Take \(v,W\) from \lemref{lem:alt}. By compactness, replacing \(W\) by
\(\widetilde W=(1-\kappa)W\) for some small \(\kappa>0\) leaves a
uniformly positive gap over \(v\) on \(J\). Put
\(u=\widetilde W/(v+\eps)\). Since \(W\le C v\), the product \(uv\)
approximates \(\widetilde W\) uniformly as \(\eps\downarrow0\).
Fix a sufficiently small \(\eps\).

For \(s>1\), \(d\E_\beta u(x,\omega)^q\le(1-\kappa)^q\).
Interpolate \(u\) between adjacent points of a fine finite mesh covering
its range and starting at zero. Denote the positive mesh values by
\(b_j\) and the corresponding piecewise linear interpolation weights by
\(\chi_j\), omitting the weight at zero. Then
\(\sum b_j\chi_j=u\), \(\sum\chi_j\le1\), and
\(\sum b_j^q\chi_j\) approximates \(u^q\) uniformly. With
\(\ell_j=b_j^{-1/(s-1)}\) we have
\(\ell_j^{-s}=b_j^q\) and \(\ell_j^{1-s}=b_j\). Hence taking \(\gamma_j\)
slightly below \(\ell_j^{-s}\) leaves strict margins in both
\eqref{eq:mass} and \eqref{eq:gain}.

For \(s=1\), \(0\le u\le1-\kappa\) after a null-set modification of the
bounded multipliers in \eqref{eq:tests}. Use just one \(\chi=u\), take
\(\ell\) large and \(\gamma\) slightly below \(1/\ell\).
This makes \(d\gamma\E_\beta\chi\) small and \(\ell\gamma\chi v\)
uniformly close to \(uv\). In either case choose a common positive
\(\delta\) from the two strict margins.
\end{proof}

\subsection{Controlling the density of endpoints}\label{sec:shortpairs}
On \(L^1([0,1])\) define the positive linear operator \(S\) by its
action on nonnegative densities,
\begin{equation}\label{eq:density}
 (Sr)(z)\dd z
   =d\int_0^1 r(x)\E_\beta
     \left[\sum_j\gamma_j\chi_j(x,\omega)\delta_{f_\omega(x)}(\dd z)\right]
       \dd x .
\end{equation}
The measure on the right is absolutely continuous since the output
under a uniform input is uniform. By \eqref{eq:mass},
\(\norm S_{1\to1}\le1-\delta\). With \(\sigma\) from
\lemref{lem:concentration}, set
\begin{equation}\label{eq:rho}
    \rho=\sum_{m=0}^\infty S^m\sigma,\qquad
    w=v+\delta,\qquad \tau(x)=\int_0^x\frac{\rho(t)}{w(t)}\dd t .
\end{equation}
Then \(\rho\) is integrable, \(\rho\ge\sigma\), and
\(S\rho=\rho-\sigma\le\rho\). The map \(\tau\) is absolutely continuous
and strictly increasing. Its inverse \(x(u)=\tau^{-1}(u)\) is Lipschitz
because \(\rho\ge1\) and \(w\) is bounded.

Choose a compact finite union \(B\) of intervals with
\(\supp v\subset B^\circ\subset B\subset D\).
For \(h>0\) sufficiently small we use input pairs
\[
                   x=x(u)\in B,\qquad y=x(u+h).
\]
They belong to \(\Omega_J\). Give them the finite measure \(R_h\)
defined by
\begin{equation}\label{eq:inputpair}
          \ind_B(x)\min\{w(x),w(y)\}\dd u .
\end{equation}
Both endpoint marginals are bounded by \(\rho(x)\dd x\), by translation
in \(u\) and the change of variable in \eqref{eq:rho}. This symmetric
choice of weight will handle both directions of monotonicity.

Let \(x^+\in\{x,y\}\) denote the input endpoint with the higher output,
using \(x\) on a decreasing slice and \(y\) on an increasing one, also
in the case of ties. Set
\begin{align*}
 E(h)&=\int d_\nu(x,y)\dd R_h(x,y),\\
 A_j(h)&=d\int\E_\beta\!\left[\chi_j(x^+,\omega)
                   d_\nu(f_\omega(x),f_\omega(y))\right]\dd R_h(x,y).
\end{align*}
By \eqref{eq:two} and \eqref{eq:ell},
\begin{equation}\label{eq:allcosts}
                        \sum_j A_j(h)\le E(h)
                 \qquad\text{for a.e. sufficiently small }h>0 .
\end{equation}
The qualification in \(h\) matters because \(R_h\) lies on a curve.
For almost every \(x\), the exceptional \(y\)'s have measure zero.
The absolutely continuous map \(y\mapsto\tau(y)-\tau(x)\) sends them
to a null set of lengths. Since \(\dd u=\rho(x)\dd x/w(x)\), Fubini
gives \eqref{eq:allcosts}.

\subsection{Comparing crossings}
We compare \(E(h)\) with the costs at the different lengths
\(\ell_jh\). For real \(a\), write \([a]_+=\max(a,0)\).

\begin{lemma}\label{lem:compare}
For all sufficiently small \(h>0\), with a finite constant \(C>0\),
\begin{align}
  E(h)&\le Ch B_\rho(Ch), \label{eq:Eupper}\\
  E(h)+\delta H(h)&\le\sum_j\gamma_j A_j(\ell_j h),
             \qquad H(h)=hB_\rho(\delta h/2).\label{eq:Elower}
\end{align}
\end{lemma}

\begin{proof}
Fix \(z\le t\) in \(J\), allowing equality, and set
\(L_0=\int_z^t\rho(r)\dd r\). First consider the mass of input pairs
crossing both thresholds. There are none unless
\(\tau(t)-\tau(z)<h\). Otherwise the starting coordinate lies between
\(\tau(t)-h\) and \(\tau(z)\). Dropping the restriction to \(B\) and
using the first endpoint weight bounds this mass from above by
\begin{equation}\label{eq:uppercross}
 \left[\int_{\tau(t)-h}^{\tau(t)} w(x(u))\dd u-L_0\right]_+
               \le\big[(v(z)+3\delta/2)h-L_0\big]_+ .
\end{equation}
Here the subtracted integral is exactly \(L_0\) by \eqref{eq:rho}.
When crossing is possible, \(w(x(u))=w(z)+O(h)\) throughout the
length-\(h\) interval, uniformly by the Lipschitz bounds on \(w\)
and \(x(\cdot)\). The final bound in \eqref{eq:uppercross} also holds
when crossing is impossible.

For the output pairs in \(\sum_j\gamma_j A_j(\ell_j h)\), first count
crossings of \(z\) alone. For \(c_z\in\supp v\), the entire interval
\((\tau(c_z)-\ell_jh,\tau(c_z))\) of starting coordinates is available,
uniformly for small \(h\). On that interval the weighted density before
multiplication by \(d\gamma_j\) is
\[
        \chi_j(c_z,\omega)\big(v(c_z)+\delta\big)+O(h).
\]
Indeed both input endpoints are within \(O(h)\) of the cut. Endpoint
equalities have zero integrated mass by absolute continuity of the
marginals and \eqref{eq:stat}. We may discard the other cuts since \(v\)
vanishes there. By \eqref{eq:gain}, the total crossing mass at \(z\)
is at least \((v(z)+4\delta)h-O(h^2)\).

A pair that crosses \(z\) but misses \(t\) has higher output in
\((z,t]\), up to a null set. For fixed \(\omega\) the choice of the
higher endpoint depends only on the sign of the slice. Its marginal
is dominated by \(\rho(x)\dd x\) for each length \(\ell_j h\).
Consequently the weighted mass to be subtracted is at most
\(\int_z^t S\rho(r)\dd r\le L_0\), by \eqref{eq:density}.
The simultaneous output crossing mass is therefore at least
\begin{equation}\label{eq:lowercross}
                   \big[(v(z)+3\delta)h-L_0\big]_+ .
\end{equation}
The same quantity \(L_0\) appears in both estimates. No upper bound
on \(\rho\) was used.

The bound \eqref{eq:uppercross} is at most
\(Ch\ind_{\{L_0\le Ch\}}\). The bound \eqref{eq:lowercross} dominates
it everywhere and exceeds it by at least \(\delta h\) if
\(L_0\le\delta h/2\). Integrate with respect to the ordered values of
the two thresholds under \(\nu\). This proves both inequalities.
\end{proof}

\subsection{Integration at the critical power}
By \lemref{lem:concentration}, both \(H(h)\) and \(ChB_\rho(Ch)\)
have lower logarithmic exponent \(s\) at zero, in the sense of
\eqref{eq:liminf}. Choose \(\eps>0\) so small that
\(\gamma_j\ell_j^{s-\eps}<1\) and \(\gamma_j\ell_j^{s+\eps}<1\) for
all \(j\). For \(R\ge1\) define
\[
           W_R(h)=\min\{h^{-s-\eps},\,R h^{-s+\eps}\}.
\]
It follows from the two strict inequalities that
\begin{equation}\label{eq:weight}
                   \gamma_j W_R(h/\ell_j)\le W_R(h).
\end{equation}
The two powers avoid having to decide integrability at the critical
exponent itself. For every fixed \(R\), \eqref{eq:Eupper} gives
\(\int_0^{h_0}W_R(h)E(h)\dd h/h<\infty\), since for all sufficiently
small \(h\) the upper bound in \eqref{eq:Eupper} is at most
\(h^{s-\eps/2}\).

Let \(M=\max(1,\max_j\ell_j)\) and take \(h_0\) small enough for all
the estimates up to \(Mh_0\). Multiply \eqref{eq:Elower} by
\(W_R(h)\dd h/h\) and integrate over \((0,h_0)\). In the \(j\)-th term
on the right substitute \(\ell_jh\) for \(h\). By \eqref{eq:weight} and
\eqref{eq:allcosts} the right side is bounded by the integral of
\(W_RE\) up to \(Mh_0\). Cancelling the finite common part gives
\begin{equation}\label{eq:cancel}
 \delta\int_0^{h_0} W_R(h)H(h)\frac{\dd h}{h}
         \le\int_{h_0}^{Mh_0} W_R(h)E(h)\frac{\dd h}{h}.
\end{equation}
The right side is bounded independently of \(R\). On the left,
\(W_R(h)\uparrow h^{-s-\eps}\). There are arbitrarily small
\(h_k\) with \(H(h_k)\ge h_k^{s+\eps/2}\). Since \(H\) is nondecreasing,
the limiting integral over \([h_k,2h_k]\) alone is at least a positive
constant times \(h_k^{-\eps/2}\). This contradicts \eqref{eq:cancel}.
The assumed failure of a scale at \(s=1+\alpha\) is impossible.

This proves \thref{th:linear}. Combined with \prref{prop:necessary},
it proves \ref{it:closure}\(\Rightarrow\)\ref{it:all} in
\thref{th:main}. The implication \ref{it:all}\(\Rightarrow\)\ref{it:rat}
is immediate.

\section{Resampling and return to a compact set}\label{sec:return}

We prove \ref{it:rat}\(\Rightarrow\)\ref{it:refresh} by contraposition.
Suppose \(\thb\) fails to be endogenous for some \(0<b<1\).
By \lemref{lem:coupling} applied to \(\thb\) there is a \(P\in\CC\)
with
\begin{equation}\label{eq:fixed}
             P\ne\Delta,\qquad P=(1-b)\Delta+bTP .
\end{equation}
All operators \(T,K,M_\omega,L\) in this section refer to the
\emph{original} law \(\theta\). Put \(a=1/b>1\). By \eqref{eq:var},
\begin{equation}\label{eq:growth}
          dD_g(KP)\ge D_g(TP)=aD_g(P)
\end{equation}
for every bounded Borel \(g\). We will construct a single rational \(J\)
on which this pair rules out every local scale. The main difficulty
is that the thresholds crossed by the pair may approach regions where
the two copies always agree.

\subsection{The closed set of agreement}
Write \(H=C_P\) for the crossing function of \(P\) and define
\[
  C=\{z:H(z,z)=0\},\qquad O=[0,1]\setminus C,\qquad r(z)=\dist(z,C).
\]
The function \(H\) is continuous, \(C\) is closed and contains both
endpoints, and \(O\ne\varnothing\) since \(P\ne\Delta\).
A \(P\)-pair of distinct values almost surely lies in one component
of \(O\). Indeed, its open span almost surely misses a countable dense
subset of \(C\), hence all of \(C\). The countably many component
endpoints are avoided by the uniform marginals. Thus \(H(z,t)=0\)
unless \(z,t\) are in the same component of \(O\), and
\begin{equation}\label{eq:rbound}
                  H(z,t)\le2\min\{r(z),r(t)\}.
\end{equation}
For example, crossing \(z\) forces at least one endpoint to lie between
\(z\) and a nearest point of \(C\).

For every fixed \(z_0\in C\),
\begin{equation}\label{eq:invariant}
                      c_{z_0}(\omega)\in C
                           \qquad\text{almost surely}.
\end{equation}
To see this take \(g=\ind_{(z_0,1]}\). Then \(D_g(TP)=0\) by
\eqref{eq:fixed}, so each \(D_g(K_iP)=0\) by the lower bound in
\eqref{eq:var}. Their average is \(\E_\beta H(c_{z_0},c_{z_0})\)
by the cut identity. In particular two thresholds separated by a point
of \(C\) have images separated by a point of \(C\), possibly equal
to one or both images. This uses monotonicity of the cut map.

For a bounded nonnegative kernel \(G\) write
\[
 G[\eta]=\iint G(z,t)\dd\eta(z)\dd\eta(t),\qquad
 (\RR G)(z,t)=d\E_\beta G(c_z,c_t),
\]
where \(\eta\) is a finite positive measure and the two cuts use the
same mark. Thus \((\RR G)[\eta]=d\E_\beta G[M_\omega\eta]\).
Using \(g=g_\eta\) in \eqref{eq:growth}, we get
\begin{equation}\label{eq:Hgrow}
                      (\RR H)[\eta]\ge a H[\eta].
\end{equation}
Indeed, \(H[\eta]=D_{g_\eta}(P)\) by the uniform marginals, and
\eqref{eq:push} gives the output identity. We use \eqref{eq:Hgrow}
as an inequality of quadratic forms on positive measures. We do not
assume a pointwise inequality for the kernels.

\subsection{A bound at the edge of the disagreement set}
The growth factor \(a>1\) in \eqref{eq:Hgrow} allows us to control
the part of this form close to \(C\). We need a kernel that vanishes
more slowly than the bound in \eqref{eq:rbound}.

\begin{lemma}\label{lem:boundary}
For some \(0<\gamma<1\), \(1<c<a\), and \(A<\infty\), the kernel
\[
  W(z,t)=\ind_{\{z,t\text{ in the same component of }O\}}
                                \min\{r(z),r(t)\}^{\gamma}
\]
satisfies
\begin{equation}\label{eq:Wgrow}
                (\RR W)[\eta]\le c\,W[\eta]+A H[\eta]
                   \qquad\text{for every finite positive }\eta .
\end{equation}
\end{lemma}

\begin{proof}
Fix \(z\in O\) and a nearest \(z_0\in C\).
By \eqref{eq:isometry} and \eqref{eq:invariant},
\[
          \E_\beta r(c_z)\le \E_\beta\ab{c_z-c_{z_0}}=r(z).
\]
To exploit disjoint events near the boundary, let
\(E_h=\{x:0<r(x)\le h\}\). Call a mark good when
\[
             \ab{c_z-c_{z_0}}\le h,\qquad
                        U_j\notin E_h\quad (j\ne i).
\]
On a good mark, \(r(c_z)\) is at most the length of the portion of
\(I(c_z,c_{z_0})\) in \(E_h\). Indeed the segment from \(c_z\) to the
first point of \(C\) in the direction of \(c_{z_0}\) has at least that
length \(r(c_z)\) and lies in the layer up to endpoints.

For a fixed \(i\), sample the missing independent input \(U_i\).
The expected length just described, restricted to good marks, is at
most the probability of
\[
   U_i\in E_h,\qquad U_j\notin E_h\ (j\ne i),\qquad
                         F(\U)\in I(z,z_0).
\]
Realize these events for all \(i\) using one vector \(\U\) and one rule
\(F\). They are disjoint, and the last condition has probability \(r(z)\).
Averaging over \(i\) and bounding the probability of a bad mark gives
\begin{align}
  d\E_\beta[r(c_z)\ind_{\rm good}] &\le r(z), \label{eq:disjoint}\\
  \Prob_\beta(\text{bad}) &\le (d-1)\Leb(E_h)+r(z)/h .\label{eq:bad}
\end{align}
No exchangeability of the input positions is needed here.

For \(0<\gamma<1\), apply H\"older's inequality on the two events,
using the full first-moment bound on the bad one. We obtain
\begin{equation}\label{eq:edge}
 d\E_\beta r(c_z)^\gamma
  \le \left[d^{\,1-\gamma}
      +d\big((d-1)\Leb(E_h)+r(z)/h\big)^{1-\gamma}\right]r(z)^\gamma .
\end{equation}
First choose \(\gamma\) near one and \(c\) with \(d^{1-\gamma}<c<a\).
Next take \(h\) small, using \(\Leb(E_h)\to0\), and finally \(\xi>0\)
small enough that the bracket is at most \(c\) for \(r(z)\le\xi\).
At \(r(z)=0\) the assertion follows from \eqref{eq:invariant}.

For two thresholds in one component use \eqref{eq:edge} on the one
closer to \(C\). For separated thresholds use \eqref{eq:invariant}.
With \(K_\xi=\{z:r(z)\ge\xi\}\), this yields the pointwise estimate
\begin{equation}\label{eq:kernelW}
         \RR W\le cW+d\ind_{K_\xi\times K_\xi}.
\end{equation}
For every nonempty compact \(K'\subset O\) there is \(e_{K'}>0\) with
\begin{equation}\label{eq:coverH}
                       H[\eta]\ge e_{K'}\,\eta(K')^2.
\end{equation}
Indeed, cover \(K'\) by finitely many neighborhoods on each of whose
squares \(H\) has a positive lower bound. One of them carries at least
\(\eta(K')\) divided by the number of neighborhoods. This follows from
continuity and \(H(z,z)>0\) on \(O\). Applying \eqref{eq:coverH} to
\(K_\xi\) in \eqref{eq:kernelW} proves \eqref{eq:Wgrow}, with no
remainder if \(K_\xi\) is empty.
\end{proof}

\subsection{Uniform return}
The next estimate holds for \emph{every} initial probability on the
same compact set, including singular probabilities.

\begin{lemma}\label{lem:return}
There are a nonempty compact \(K_0\subset O\), a Lipschitz function
\(0\le\phi\le1\) vanishing off \(K_0\), and an integer \(n\ge1\)
such that the paths \eqref{eq:chain} satisfy
\begin{equation}\label{eq:return}
          d^n\E\left[\left(\int\phi(z_n)\dd\eta(z)\right)^2\right]>4
                        \qquad(\eta\in\PP(K_0)).
\end{equation}
\end{lemma}

\begin{proof}
Put \(\eta_0=\eta\), \(\eta_j=M_{\omega_j}\eta_{j-1}\), and write
\[
           D_j=d^j\E H[\eta_j],\qquad B_j=d^j\E W[\eta_j].
\]
By \eqref{eq:Hgrow} and \eqref{eq:Wgrow},
\(D_{j+1}\ge aD_j\) and \(B_{j+1}\le cB_j+AD_j\). Hence for \(D_0>0\),
\begin{equation}\label{eq:ratio}
      D_j\ge a^j D_0,\qquad
      \frac{B_j}{D_j}\le(c/a)^j\frac{B_0}{D_0}+\frac{A}{a-c}.
\end{equation}
Choose \(\zeta>0\) so small that \(K_0=\{r\ge\zeta/2\}\) is nonempty
and \(2\zeta^{1-\gamma}(1+A/(a-c))<1/2\).
Let \(\phi\) be zero on \(\{r\le\zeta/2\}\), one on \(\{r\ge\zeta\}\)
and linear in \(r\) between these sets. We have
\begin{equation}\label{eq:cutoff}
             H(z,t)\le \phi(z)\phi(t)+2\zeta^{1-\gamma}W(z,t).
\end{equation}
When both distances are at least \(\zeta\) the first term suffices.
Otherwise use \eqref{eq:rbound} and the vanishing of \(H\) between
different components.

If \(\eta\in\PP(K_0)\), then \(D_0\ge e_{K_0}\) by \eqref{eq:coverH}
and \(B_0\le1\). Choose \(n\) large enough for
\((c/a)^n/e_{K_0}\le1\) and \(a^n e_{K_0}>8\).
Integrating \eqref{eq:cutoff} against \(\eta_n\otimes\eta_n\) and using
\eqref{eq:ratio}, we get
\[
    d^n\E\big[(\eta_n\phi)^2\big]\ge D_n-2\zeta^{1-\gamma} B_n
                                   >D_n/2>4.
\]
The shared marks in \eqref{eq:chain} give
\(\eta_n\phi=\int\phi(z_n)\dd\eta(z)\), as required.
\end{proof}

\subsection{One rational domain for every exponent}\label{sec:oneJ}
It remains to put the intermediate cuts inside a test domain. The
domain must also force \emph{every} candidate scale to charge \(K_0\).
Merely taking a large compact subset of \(O\) need not ensure this.

Let \(u_j=L^j\phi\) for \(0\le j\le n\). These functions are continuous
by \eqref{eq:isometry} and vanish on \(C\) by \eqref{eq:invariant}.
Taking \(\eta=\delta_z\) in \eqref{eq:return} shows that \(u_n>0\)
on \(K_0\). Choose numbers
\[
   0=\eps_0<\eps_1<\cdots<\eps_{n-1}<\min_{K_0}u_n,\qquad
                        2d^n\sum_{j=1}^{n-1}\eps_j<1 ,
\]
using just \(\eps_0=0\) if \(n=1\). The compact set on the left of
the following inclusion lies in the open set on the right,
\begin{equation}\label{eq:sandwich}
    K_0\ \cup\!\!\bigcup_{j=1}^{n-1}\{u_j\ge\eps_j\}
        \ \subset\ \bigcup_{j=1}^{n}\{u_j>\eps_{j-1}\}
        \ \subset\ O .
\end{equation}
Choose a finite union \(J\) of closed intervals with rational endpoints
inside the middle set, whose interior \(D\) covers the compact set.
This is possible by a finite subcover.

Suppose \(s,\mu\) form a local scale on \(J\). We first show
\(\mu(K_0)>0\). Take any \(z\in\supp\mu\). For some \(j\ge1\) we have
\(u_j(z)>\eps_{j-1}\), by the choice of \(J\). Since \(u_j=Lu_{j-1}\),
with positive probability \(u_{j-1}(c_z)>\eps_{j-1}\). Every such cut
is in \(D\), including when \(j=1\), in which case \(\phi(c_z)>0\).
By \eqref{eq:support} we may select one in \(\supp\mu\).
For \(j>1\) continue from that point, decreasing \(j\) each time.
We reach a support point in the open set \(\{\phi>0\}\subset K_0\),
proving the claim. This argument also starts from an endpoint atom of
\(\mu\), where the input inequality itself is never tested.

For \(\eta\in\PP(K_0)\), put
\[
   Y=\int\phi(z_n)\dd\eta(z),\qquad
   Y_D=\int\phi(z_n)\prod_{k=1}^{n-1}\ind_D(z_k)\dd\eta(z).
\]
At an intermediate step \(1\le k<n\), if \(z_k\notin D\), the conditional expectation of
\(\phi(z_n)\) given the path so far is \(u_{n-k}(z_k)\le\eps_{n-k}\)
by \eqref{eq:sandwich}. Summing the possible losses gives
\[
      \E(Y-Y_D)\le\sum_{j=1}^{n-1}\eps_j,\qquad
      d^n\E Y_D^2\ge d^n\E Y^2-2d^n\E(Y-Y_D)>3 .
\]
In the second estimate we used \(0\le Y_D\le Y\le1\).
Now take \(\eta=\mu|_{K_0}/\mu(K_0)\). Restricting the starting
measure in \eqref{eq:path} to \(K_0\) only decreases its left side.
As \(\phi\) vanishes outside \(K_0\), this gives
\begin{equation}\label{eq:contradiction}
                 3< d^n\E Y_D^2
                     \le d^n\E Y_D^{\,s}
                     \le\left(\frac{\mu\phi}{\mu(K_0)}\right)^s\le1 .
\end{equation}
The inequality \(Y_D^2\le Y_D^s\) is the only comparison of different
powers needed for this direction. The contradiction proves
\ref{it:rat}\(\Rightarrow\)\ref{it:refresh}. Since
\(\thb\Rightarrow\theta\) as \(b\uparrow1\),
\ref{it:refresh}\(\Rightarrow\)\ref{it:closure} follows, completing
the proof of \thref{th:main}.

\begin{corollary}[Pair criterion]\label{cor:pair}
A stationary law lies in \(\overline{\EE_d}\) if and only if there is
no symmetric uniform-marginal coupling \(P\ne\Delta\) satisfying
\eqref{eq:expansion} for some \(a>1\).
\end{corollary}

\begin{proof}
Such a pair would also satisfy \eqref{eq:expansion} for \(\thb\)
with factor \(ba>1\) whenever \(1/a<b<1\). This contradicts
\lemref{lem:expansion} and \thref{th:main} for any law in the closure.
Conversely, outside the closure \thref{th:main} gives some \(b<1\)
for which \eqref{eq:fixed} and \eqref{eq:growth} furnish the pair.
\end{proof}

\section{Endogeny at positive resampling rates}\label{sec:endpoint}

The conclusion of \thref{th:main} concerns approximation. For a law
that already includes some independent uniform resampling, the same
test decides endogeny itself.

\begin{theorem}\label{th:endpoint}
For \(0<b<1\), one has \(\thb\in\overline{\EE_d}\) if and only if
\(\thb\in\EE_d\). In particular, if the infimum of the resampling
probabilities sufficient for endogeny is positive, it is attained.
\end{theorem}

To explain the extra step, suppose again that \(\thb\) is nonendogenous
and take \(P\) as in \eqref{eq:fixed}. The argument in
\secref{sec:return} produced a return with weight \(d^n\). To disprove
a local scale for \(\thb\) itself we need the smaller weight \((bd)^n\).
The gain \(a=1/b\) in \eqref{eq:Hgrow} is exactly used up by this
change. We recover strict growth by examining equality in the variance
bound \eqref{eq:var}.

\subsection{Equality in successive variance bounds}
The costs \(D_g\) extend to \(g\in L^2(\Leb)\) for any pair with uniform
marginals. Define the closed subspace
\[
  \mathcal N=\{g\in L^2(\Leb):D_g(P)=0\},
       \qquad V(g)=\dist_{L^2(\Leb)}(g,\mathcal N)^2 .
\]
Let \(Q\) be the orthogonal projection onto \(\mathcal N^\perp\),
so \(V(g)=\norm{Qg}_2^2\). For \(u\in\mathcal N\),
\eqref{eq:fixed} and \eqref{eq:var} imply \(D_u(KP)=0\), hence
\(u\circ f_\omega\in\mathcal N\) almost surely. Iteration gives
\(D_u(K^jP)=0\) for every \(j\). Write
\[
       \mathcal D_j(g)=(bd)^jD_g(K^jP),\qquad
       g_j=g\circ f_{\omega_1}\circ\cdots\circ f_{\omega_j}.
\]
Thus \(\mathcal D_j(g)=(bd)^j\E D_{g_j}(P)\), and applying
\eqref{eq:growth} to each slice shows that \(\mathcal D_j(g)\) is
nondecreasing in \(j\). Each \(g_j\) is square integrable for almost
every sequence of marks by stationarity. All these assertions extend
from bounded functions by \(L^2\) approximation.

\begin{lemma}\label{lem:equality}
If \(\mathcal D_n(g)=\mathcal D_0(g)\) for some \(n\ge1\), then
\[
                      \mathcal D_0(g)\le 2 b^n V(g).
\]
\end{lemma}

\begin{proof}
Suppose first \(\mathcal D_1(g)=\mathcal D_0(g)\). By
\eqref{eq:fixed} this is equality in the upper variance bound
\eqref{eq:var}. Write \(G=g(F(\mathbf x))\) as a function in
\(L^2(\theta\otimes\Leb^d)\), and let \(Q_i\) act as \(Q\) in
coordinate \(i\). We claim
\begin{equation}\label{eq:mixed}
                       Q_iQ_jG=0\qquad(i\ne j).
\end{equation}

To prove the claim, first condition on \(F\) and on the directing
measures \(\lambda_i\) of the \(P\)-pairs as in \lemref{lem:coupling}.
On this product space decompose \(G\) by applying in each coordinate
either averaging against \(\lambda_i\) or identity minus that averaging.
The \(2^d\) terms are orthogonal. A term with \(k\ge1\) centered
coordinates contributes its squared norm once to the variance
and \(k\) times to the sum of single-coordinate variances.
Equality after integration forces every term with \(k\ge2\) to vanish
almost surely. Thus, conditionally, \(G\) is a sum of single-coordinate
functions and a constant.

It follows that the mixed difference of \(G\) in coordinates \(i,j\)
vanishes when the two alternatives in each coordinate are independent
\(P\)-pairs and the other inputs are uniform. Indeed, given the
directing measures, all four evaluations use vectors of the same
product law. After removing the conditioning, for almost every choice
of the other variables and the \(i\)-pair, the \(i\)-difference as a
function of \(x_j\) belongs to \(\mathcal N\). Applying \(Q_j\) kills
that difference. Since \(Q_j\) acts in a separate coordinate, the
\(i\)-difference of \(Q_jG\) vanishes almost surely. This proves
\eqref{eq:mixed} by the definition of \(\mathcal N\).
The interchange is also immediate on product functions and extends
by continuity, as taking a \(P\)-difference is bounded on \(L^2\).

The vectors \(Q_iG\) are pairwise orthogonal by \eqref{eq:mixed}.
For \(u\in\mathcal N\), \(Q_i(u\circ F)=0\) by invariance of
\(\mathcal N\) under almost every slice. Bessel's inequality gives
\[
  d\E_\beta V(g\circ f_\omega)
   =\sum_i\norm{Q_iG}_2^2
   \le \norm{G-u\circ F}_2^2=\norm{g-u}_2^2.
\]
Take the infimum over \(u\). If the costs agree through step \(n\),
the nonnegative gap
\(\mathcal D_1(g_j)-\mathcal D_0(g_j)\) has expectation zero at every
\(j<n\). The one-step estimate applied successively therefore gives
\(d^n\E V(g_n)\le V(g)\). Finally \(D_h(P)=D_{Qh}(P)\le2V(h)\)
since \(P\in\CC\) has nonnegative cross moment for identical functions.
Thus \(\mathcal D_0(g)=\mathcal D_n(g)\le2b^n V(g)\).
\end{proof}

\subsection{Uniform strict growth away from the boundary}
Retain \(C,O,r,H,W,\gamma,c,A\) from \secref{sec:return}. For any finite
positive \(\eta\), iterating the cut identity gives
\[
             \mathcal D_j(g_\eta)=(bd)^j\E H[\eta_j],
 \qquad \eta_0=\eta,\qquad \eta_j=M_{\omega_j}\eta_{j-1}.
\]
This follows by applying \eqref{eq:push} first to a pair with law
\(K^{j-1}P\), which has uniform marginals, and then to the remaining
independent marks.

\begin{lemma}\label{lem:strict}
For every \(M>0\) there are \(N\ge1\) and \(\varepsilon>0\) such that
\begin{equation}\label{eq:strict}
    \mathcal D_N(g_\eta)\ge(1+\varepsilon)H[\eta]
                  \qquad\text{whenever } W[\eta]\le M H[\eta].
\end{equation}
\end{lemma}

\begin{proof}
It suffices by homogeneity to treat \(H[\eta]=1\).
We show that the set of \(Qg_\eta\) with \(H[\eta]=1,\ W[\eta]\le M\)
is relatively compact in \(L^2(\Leb)\).

Let \(\bar P\) be the coupling that samples \(X\) uniformly, sets
\(X'=X\) on \(C\), and otherwise draws \(X'\) uniformly in the
component of \(O\) containing \(X\), independently given the component.
Functions constant on each of these components, arbitrary on \(C\),
lie in \(\mathcal N\). Subtracting the component averages and keeping
zero on \(C\) therefore gives
\begin{equation}\label{eq:compact}
      V(g_\eta)\le \tfrac12 D_{g_\eta}(\bar P)\le W[\eta].
\end{equation}
For the second bound use \eqref{eq:rbound} for \(C_{\bar P}\), which
holds by the same uniform-marginal argument. If \(\eta\) is restricted
to \(\{r\le t\}\), that bound improves to
\[
             \norm{Qg_{\eta|_{\{r\le t\}}}}_2^2
                         \le t^{1-\gamma}W[\eta].
\]
On the complementary part the total mass is bounded for each \(t>0\)
by \eqref{eq:coverH} on \(\{r\ge t\}\). Distribution functions of
positive measures of bounded mass form a relatively compact set in
\(L^2(\Leb)\), by weak subsequences and convergence off countably many
atoms. The bounded projection \(Q\) preserves relative compactness.
The small tail estimate now proves the claim by total boundedness.

On the compact closure, \(\mathcal D_0(g)=1\) and
\(\norm g_2^2\le M\). In fact each \(\mathcal D_j\) is continuous in
\(L^2(\Leb)\) and unchanged by the projection \(Q\), since all the
\(K^jP\) have uniform marginals and kill differences of functions in
\(\mathcal N\). Choose \(N\) with \(2b^N M<1\). By
\lemref{lem:equality}, \(\mathcal D_N(g)>1\) throughout the compact
closure, giving the uniform gap in \eqref{eq:strict}.
\end{proof}

\begin{proof}[Proof of \thref{th:endpoint}]
For a starting measure \(\eta\), set
\[
        D'_j=(bd)^j\E H[\eta_j],\qquad B'_j=(bd)^j\E W[\eta_j].
\]
These are \(b^j\) times the quantities of \lemref{lem:return}. Thus
\(D'_j\) is nondecreasing and the ratio estimate \eqref{eq:ratio}
is unchanged. Choose \(\zeta,K_0,\phi\) as in that lemma and put
\(M=2(1+A/(a-c))\). For all sufficiently large \(j\), uniformly for
\(\eta\in\PP(K_0)\), we have \(B'_j\le (M/2)D'_j\) and
\(D'_j\ge e_{K_0}>0\).

Apply \lemref{lem:strict} conditionally to \(\eta_j\) on the event
\(W[\eta_j]\le M H[\eta_j]\). On its complement use the nondecrease
of the costs and \(H[\eta_j]\le W[\eta_j]/M\). We obtain
\[
          D'_{j+N}\ge D'_j+\varepsilon(D'_j-B'_j/M)
                             \ge(1+\varepsilon/2)D'_j .
\]
Consequently \(D'_n\) tends to infinity uniformly over the stated
initial probabilities. By \eqref{eq:cutoff}, for a common large \(n\),
\[
         (bd)^n\E\big[(\eta_n\phi)^2\big]\ge D'_n/2>4.
\]
We can now repeat \secref{sec:oneJ} with weight \((bd)^n\) in
place of \(d^n\). Indeed, a local scale for \(\thb\) satisfies
\eqref{eq:measure} with factor \((bd)^{1/s}\) and the original mark law,
because the resampled constants have zero increments. The support
conclusion is unchanged as \(b>0\), and the iterated inequality has
factor \((bd)^n\). Using \(2(bd)^n\sum_j\eps_j<1\) in the choice
of the intermediate levels yields the very same contradiction
\eqref{eq:contradiction} for \(\thb\). Thus \(\thb\notin\overline{\EE_d}\).

Endogenous laws belong to the closure by definition. If the infimum
of sufficient resampling rates lies in \((0,1)\), continuity of
\(b\mapsto\thb\) puts the law at this infimum in the closure and hence
in \(\EE_d\). At resampling rate one the rule ignores every input.
\end{proof}

\section{Sharp resampling bounds and discretization}\label{sec:sharp}

The cost in \eqref{eq:local} determines exactly how much independent
resampling is required. We first give a variational formula and then
evaluate it for a continuous example and its discretizations.

\subsection{A variational formula}
For \(J,s,\mu\) as in Definition~\ref{def:scale}, let
\(\lambda_\theta(J,s,\mu)\) be the least \(\lambda\ge0\) such that
\begin{equation}\label{eq:costratio}
     d\E_\beta\ab{g_\mu(f_\omega(x))-g_\mu(f_\omega(y))}^{s}
                   \le\lambda\ab{g_\mu(x)-g_\mu(y)}^s
        \quad\text{a.e. on }\Omega_J ,
\end{equation}
with value \(+\infty\) if no finite constant works. Define
\begin{equation}\label{eq:lambda}
 \Lambda(\theta)=\sup_{J\in\JJ}\ \min_{\substack{1\le s\le2\\\mu\in\PP(J)}}
                 \lambda_\theta(J,s,\mu),\qquad
 \Lambda_s(\theta)=\sup_{J\in\JJ}\ \min_{\mu\in\PP(J)}
                 \lambda_\theta(J,s,\mu).
\end{equation}

\begin{lemma}\label{lem:closed}
The minima in \eqref{eq:lambda} are attained whenever finite.
Both \(\Lambda\) and \(\Lambda_s\) are lower semicontinuous in
\(\theta\) among stationary laws.
\end{lemma}

\begin{proof}
For fixed \(J\), the constraint \eqref{eq:costratio} is closed in
\((\theta,s,\mu,\lambda)\) for finite \(\lambda\).
To see this take a converging sequence of data and couple the maps as
in \prref{prop:necessary}. At independent uniform \(x,y\), the two random
outputs of a slice converge in probability and their limits are uniform.
If \(\mu_j\Rightarrow\mu\) and \(t_j\to t\) with \(\mu\{t\}=0\), then
\(g_{\mu_j}(t_j)\to g_\mu(t)\), by sandwiching between continuity points.
Thus all scaled input and output values converge in probability,
since the exceptional atoms form a countable set. Boundedness gives
\(L^1\) convergence of the powers, also after expectation over the marks.
The a.e. inequality on \(\Omega_J\) passes to the limit. Compactness
of \([1,2]\times\PP(J)\) proves attainment and lower semicontinuity for
the minima, which is preserved by taking suprema.
\end{proof}

\subsection{A universal first-power bound}

\begin{proposition}\label{prop:universal}
For every stationary coordinatewise monotone rule law,
\[
                  0\le\Lambda(\theta)\le\Lambda_1(\theta)\le\sqrt d .
\]
\end{proposition}

\begin{proof}
Write \(\sigma_i(F)\in\{-1,1\}\) for the sign of coordinate \(i\),
positive for nondecreasing. On the centered subspace of \(L^2(\Leb)\)
define \(B h\) to be the centered version of
\[
                  x\longmapsto\sum_i\E[\sigma_i(F)h(F_i(x))].
\]
For a centered \(k\), stationarity and Cauchy--Schwarz give
\[
   \ab{\langle k,Bh\rangle}
     =\left|\E\left[h(F(\U))\sum_i\sigma_i(F)k(U_i)\right]\right|
     \le\sqrt d\,\norm{k}_2\norm{h}_2 .
\]
The cross terms in the square of the sum vanish by independence and
centering. Moreover if \(h\) is nondecreasing, then for a.e. \(x<y\),
\begin{equation}\label{eq:Binc}
         Bh(y)-Bh(x)=\sum_i\E\ab{h(F_i(y))-h(F_i(x))}.
\end{equation}
In particular \(B\) preserves the cone of nondecreasing functions.

Take \(h_0(x)=x-1/2\) and \(\lambda>\sqrt d\). The series
\[
                  h=\sum_{k\ge0}\lambda^{-k} B^k h_0
\]
converges in \(L^2\), and \(Bh=\lambda(h-h_0)\). Both \(h\) and
\(h-h_0\) have nondecreasing representatives on \((0,1)\), by taking
an a.e. convergent subsequence of partial sums. Thus \(h\) is locally
bounded and its increment measure dominates Lebesgue measure. Restrict
that increment measure to \(J\) and normalize to get a probability
\(\mu\). Before normalization this leaves increments inside any one
component unchanged and can only reduce output increments. Endpoint
conventions are immaterial by \eqref{eq:stat}. Since
\(Bh(y)-Bh(x)\le\lambda(h(y)-h(x))\), \eqref{eq:Binc} proves
\eqref{eq:costratio} with \(s=1\). Let \(\lambda\downarrow\sqrt d\).
\end{proof}

\begin{corollary}[Exact retention threshold]\label{cor:critical}
Write \(b_*(\theta)=\sup\{b\in[0,1]:\thb\in\EE_d\}\). Then
\begin{equation}\label{eq:bcrit}
  b_*(\theta)=\frac{1}{\max\{1,\Lambda(\theta)\}},\qquad
  \thb\in\overline{\EE_d}\quad\Longleftrightarrow\quad b\le b_*(\theta).
\end{equation}
For \(b<1\), the same equivalence holds with \(\EE_d\) in place of
\(\overline{\EE_d}\). In particular \(b\le1/\sqrt d\) guarantees
endogeny for \(d\ge2\).
\end{corollary}

\begin{proof}
For \(b>0\) all costs in \eqref{eq:costratio} scale by \(b\), since
constant rules contribute zero. By \thref{th:main} and
\lemref{lem:closed}, \(\thb\in\overline{\EE_d}\) exactly when
\(b\Lambda(\theta)\le1\). The law \(\theta_0\) is endogenous, and
\thref{th:endpoint} gives endogeny throughout this range for \(0<b<1\).
This identifies the supremum, whether or not the original law is
endogenous. The universal bound follows from \prref{prop:universal}.
\end{proof}

\subsection{Normalized Gaussian addition}
Let \(\Phi,\varphi\) be the standard normal distribution function and
density. Write \(G_d\) for the deterministic rule, and also for its law,
given in rank coordinates by
\begin{equation}\label{eq:gauss}
    G_d(\xx)=\Phi\left(-\frac1{\sqrt d}
                          \sum_{i=1}^d\Phi^{-1}(x_i)\right)
                        \qquad(\xx\in(0,1)^d).
\end{equation}
A monotone extension to the boundary is immaterial.

\begin{proposition}\label{prop:gaussian}
For \(d\ge2\),
\begin{equation}\label{eq:gaussianlambda}
       \Lambda_s(G_d)=d^{1-s/2}\quad(1\le s\le2),\qquad
                         \Lambda(G_d)=1.
\end{equation}
Thus \(G_d\) is nonendogenous and belongs to \(\overline{\EE_d}\).
For the resampled rule \((G_d)_b\), exponent \(s\) works on every
domain exactly when \(b\le d^{s/2-1}\).
\end{proposition}

\begin{proof}
For a given \(J\), put \(A=\Phi^{-1}(J)\). Take \(\mu\) to be the
image under \(\Phi\) of normalized Lebesgue measure on \(A\). Then
\(t\mapsto g_\mu(\Phi(t))\) is globally \(1/|A|\)-Lipschitz and has
slope \(1/|A|\) on every component of \(A\). In normal units a change
of one input is divided in magnitude by \(\sqrt d\). This gives the
upper bound \(d^{1-s/2}\) in \eqref{eq:costratio}.

For the converse take \(J_R=[\Phi(-R),\Phi(R)]\) with \(R>1\).
If \eqref{eq:costratio} holds, the proof of \lemref{lem:measure}
and Jensen's inequality give
\begin{equation}\label{eq:necessarytest}
       d^{1/s}\mu(Lh)\le\lambda^{1/s}\mu h
\end{equation}
for nonnegative bounded \(h\) vanishing off \(J_R^\circ\).
Let \(\chi_R(t)=\min(1,(R-|t|)_+)\) and define
\(h(\Phi(t))=\varphi(t)\chi_R(t)\), with \(h(0)=h(1)=0\).
For \(z=\Phi(t)\), the inverse cut in normal units has law
\(N(-\sqrt d\,t,d-1)\). Completing the square gives
\begin{equation}\label{eq:tilt}
    Lh(\Phi(t))=\frac{\varphi(t)}{\sqrt d}\,
                     \E\chi_R\big(-t/\sqrt d+\sqrt{1-1/d}\,Z\big),
                        \qquad Z\sim N(0,1).
\end{equation}
The expectation is at least \(1-\eps_R\) for all \(|t|\le R\) with
\(\eps_R\to0\), since \(R-1-R/\sqrt d\to\infty\). Integrate this
lower bound in \eqref{eq:necessarytest} and use \(h(\Phi(t))\le\varphi(t)\).
The integral of \(\varphi\circ\Phi^{-1}\) over \(J_R\) against any
probability there is positive, including for endpoint measures. Hence
\[
                     \lambda\ge d^{1-s/2}(1-\eps_R)^s .
\]
This bound holds on the same \(J_R\) for all \(s\), so it gives both
lower bounds in \eqref{eq:gaussianlambda}. The innovations of \(G_d\)
are deterministic while the root is uniform. The remaining claims follow
from \thref{th:main} and the scaling of the costs.
\end{proof}

\subsection{Finite input grids}
A rule law has a \emph{finite input grid} if there is a fixed finite
partition of \([0,1]\) into intervals such that almost every sampled map
is constant, up to null sets, on each product of cells. Output values
can still have a continuous distribution.

\begin{lemma}\label{lem:grid}
For a stationary law with a finite input grid, any feasible constant
\(\lambda\) in \eqref{eq:costratio} on \(J\) is feasible there with
\(s=1\), possibly after changing \(\mu\). In particular
\(\Lambda(\theta)=\Lambda_1(\theta)\).
\end{lemma}

\begin{proof}
Every cut \(c_z\) takes values in the finite set of grid boundaries
including 0 and 1, for almost every mark simultaneously for all \(z\).
If \(\mu\) has any atoms, form the nonzero finite measure
\(\eta=\sum_{z:\mu\{z\}>0}\mu\{z\}^s\delta_z\).
For a grid boundary \(t\in D\), \lemref{lem:measure} with the factor
\(\lambda^{1/s}\) on the right and \(h=\ind_{\{t\}}\) gives
\[
  d\E_\beta (M_\omega\eta)\{t\}
      \le d\E_\beta\big[(M_\omega\mu)\{t\}^s\big]
      \le \lambda\,\mu\{t\}^s=\lambda\,\eta\{t\}.
\]
The first inequality uses \(\sum a_j^s\le(\sum a_j)^s\) for nonnegative
\(a_j\). As the image is carried by grid boundaries, summing proves
the measure inequality at \(s=1\) for the normalized \(\eta\).
If \(\mu\) is atomless, the same singleton inequalities give
\((M_\omega\mu)(D)=0\) almost surely. Then \(\mu\) itself works at
\(s=1\).
\end{proof}

\begin{corollary}[A finite matrix]\label{cor:gridmatrix}
Let \(t_1,\ldots,t_m\) be the internal grid boundaries and put
\[
                    A_{ij}=d\Prob_\beta(c_{t_i}=t_j).
\]
Then \(\Lambda(\theta)\) is the spectral radius \(\rho(A)\), taken
as zero if the grid has one cell.
\end{corollary}

\begin{proof}
By \lemref{lem:grid} it suffices to use \(s=1\). On a domain \(J\),
let \(S\eta=d(\E_\beta M_\omega\eta)|_{D}\). After one application
the image is supported on the grid boundaries in \(D\). Subsequent
applications use the corresponding principal submatrix of \(A\)
acting on row vectors of masses. For \(\lambda>\rho(A)\) and any
\(\eta\in\PP(J)\), the series
\(\mu=\sum_{k\ge0}\lambda^{-k}S^k\eta\) converges since all terms
after the first are dominated by the full nonnegative matrix iteration.
Then \(S\mu\le\lambda\mu\) and normalization gives the required scale.

If \(\rho(A)>0\), take a nonnegative right Perron vector \(v\ne0\).
For \(0\le\lambda<\rho(A)\), choose small disjoint closed intervals
about exactly the \(t_i\) with \(v_i>0\). On their union \(J\) let
\(h\) consist of linear tents of heights \(v_i\) at the centers, zero
at the endpoints and elsewhere. Then \(dLh(t_i)=\rho(A)v_i\) at every
such center. The function \(Lh\) depends only on the values at grid
boundaries, so shrinking the intervals leaves it unchanged. It is
continuous by \eqref{eq:isometry}. The intervals may therefore be
chosen so that \(dLh>\lambda h\) throughout \(J\). This contradicts
the integrated condition \(S\mu\le\lambda\mu\) for any
\(\mu\in\PP(J)\).
\end{proof}

\begin{theorem}[Discontinuity under discretization]\label{th:discrete}
Let \(d\ge2\) and let stationary monotone laws \(\theta_n\) with finite
input grids converge weakly to \(G_d\). Then
\begin{equation}\label{eq:discrete}
  \lim_{n\to\infty}\Lambda(\theta_n)=\sqrt d,\qquad
  \lim_{n\to\infty} b_*(\theta_n)=1/\sqrt d,\qquad b_*(G_d)=1.
\end{equation}
Such approximations exist with symmetric nonincreasing maps. In particular
the universal retention probability in Corollary~\ref{cor:critical} is sharp.
\end{theorem}

\begin{proof}
Combining Lemmas~\ref{lem:grid} and~\ref{lem:closed} with
\prref{prop:gaussian} gives
\[
      \liminf_n\Lambda(\theta_n)
       =\liminf_n\Lambda_1(\theta_n)\ge\Lambda_1(G_d)=\sqrt d.
\]
The opposite bound and the retention formula follow from
Corollary~\ref{cor:critical}.

For existence, partition each input axis into \(n\) equal intervals.
On each product cell use the conditional distribution of \(G_d(\U)\)
given that cell. Evaluate its quantile at a single uniform innovation,
shared by all cells. Moving a cell up in any coordinate decreases this
conditional law in stochastic order, as seen by coupling inputs with
the same positions inside their cells. Hence every resulting map can
be chosen nonincreasing and symmetric. Averaging over the innovation
preserves the uniform marginal exactly. The cell oscillations tend to
zero at every interior point by continuity of \eqref{eq:gauss}.
Bounded convergence gives the claimed \(L^1\) approximation.
\end{proof}

\begin{figure}[!htbp]
\centering
\begin{tikzpicture}[x=8.5cm,y=7.6cm,>=Latex,every node/.style={font=\small}]
\def\ordin{.70710678}
\fill[sea] (0,.61)-- plot[domain=0:1,samples=60] (\x,{2^((\x-1)/2)}) --(1,.61)--cycle;
\draw[slate!90,thin,->] (-.025,.61)--(1.09,.61) node[right] {\(s\)};
\draw[slate!90,thin,->] (0,.60)--(0,1.065) node[above] {\(b\)};
\draw[slate!55,densely dotted] (0,1)--(1,1)--(1,.61);
\draw[slate!55,densely dotted] (0,.8408964)--(.5,.8408964)--(.5,\ordin);
\draw[earth,dashed,thick] (0,\ordin)--(1.025,\ordin);
\draw[pine,line width=1.25pt] plot[domain=0:1,samples=60] (\x,{2^((\x-1)/2)});
\foreach \x/\y in {0/.70710678,.5/.8408964,1/1}
 \fill[pine](\x,\y) circle(1.9pt);
\foreach \x/\l in {0/1,.5/{3/2},1/2}{
 \draw[slate] (\x,.61)--(\x,.601) node[below=1.3pt]{\(\l\)};
}
\foreach \y/\l in {.70710678/{1/\sqrt{2}},.8408964/{2^{-1/4}},1/1}{
 \draw[slate] (0,\y)--(-.009,\y) node[left=1.5pt]{\(\l\)};
}
\node[anchor=west,pine] at (.11,.93) {\(b=2^{s/2-1}\)};
\node[pine] at (.70,.778) {feasible};
\node[earth,font=\footnotesize] at (.52,.66) {limiting retention threshold for finite grids};
\end{tikzpicture}
\caption{Binary Gaussian addition. The shaded region is the visible part
of the set of feasible pairs \((s,b)\) for all test domains. The dashed
line gives the limiting supremum of \(b\) for grid approximations even
when the exponent may vary with the domain.}\label{fig:gauss}
\end{figure}
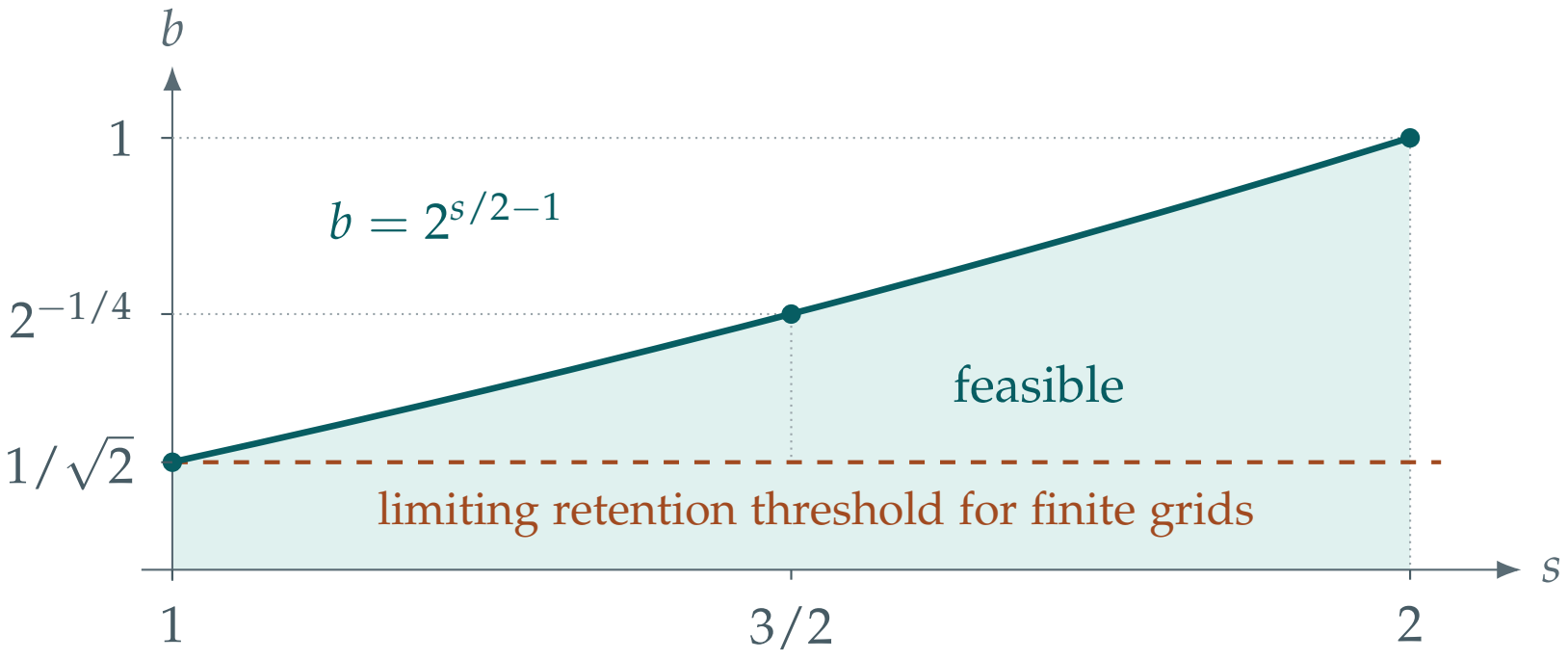

For example, with two inputs the critical resampling rate \(1-b_*\)
tends to \(1-1/\sqrt2\) on the grids, while it vanishes for the
limiting rule. Figure~\ref{fig:gauss} identifies where this difference
arises. Finite grids always admit the first power whenever they admit
any power. At the Gaussian limit the first power retains the same
obstruction, but the second power removes it.

\subsection{The size of the effect on a uniform grid}
For the particular approximation just constructed, one can bound the
critical rate explicitly at every finite \(n\ge2\). Let \(C_n(t)\)
be the index of the cell containing \(\Phi(t)\) in the uniform partition
into \(n\) intervals. For standard normal \(X,Y\) with joint normal law
and correlation \(-1/\sqrt d\), define
\[
        P_{jk}=\Prob\{C_n(Y)=k\mid C_n(X)=j\},\qquad
        m_j=\E[X\mid C_n(X)=j].
\]
The pair \(X,Y\) has the joint law of one normal input and the normal
output of \eqref{eq:gauss}. The cellwise quantile construction preserves
this joint law at the level of cells.

\begin{proposition}\label{prop:finitebound}
For these grid laws \(\theta_n\), with \(\mathbf 1^\perp\) the centered
subspace of \(\R^n\),
\begin{equation}\label{eq:finitebound}
  \sqrt d\,\frac1n\sum_{j=1}^n m_j^2
       \ \le\ \Lambda(\theta_n)
       =d\,\norm{P|_{\mathbf 1^\perp}}_{2\to2}
       \ \le\ \sqrt d .
\end{equation}
The middle quantity is nondecreasing under nested grid refinement.
\end{proposition}

\begin{proof}
Let \(D_0h=(h_{j+1}-h_j)_{j=1}^{n-1}\), and let \(A\) be the matrix
in Corollary~\ref{cor:gridmatrix}. For a decreasing slice, a cut at
\(j/n\) means that the output exceeds its threshold on cell \(j\) and
fails to exceed it on cell \(j+1\). Expressing a vector \(h\) by its
successive increments gives
\[
                  D_0P=-d^{-1}A^{\mathsf T}D_0 .
\]
The matrix \(P\) is symmetric by exchangeability of \(X,Y\), and
\(D_0\) is invertible from \(\mathbf1^\perp\) to \(\R^{n-1}\). The
spectral radius formula proves the equality. Its variational expression
is \(d\) times the supremum of
\(\ab{\E[h(X)h(Y)]}/\E[h(X)^2]\) over nonzero centered functions of the
cell index. This proves monotonicity under refinement.

Take \(h(X)=m_{C_n(X)}\), an odd function up to null sets. Put
\(r=1/\sqrt d\). Represent \(X,-Y\) as
\(\sqrt r Z+\sqrt{1-r}Z_i\) for \(i=1,2\), with \(Z,Z_1,Z_2\)
independent standard normals. Then
\[
 -\E[h(X)h(Y)]=\E\big[(\E[h(X)\mid Z])^2\big]
   \ge \big(\E[Zh(X)]\big)^2
   =r\big(\E[h(X)^2]\big)^2 .
\]
The last equality uses \(\E[Z\mid X]=\sqrt r X\) and
\(\E[Xh(X)]=\E[h(X)^2]\). This gives the lower bound. The upper one
is \prref{prop:universal}.
\end{proof}

\begin{table}[htbp]
\centering
\caption{Binary Gaussian addition on uniform input grids. The finite
rows are numerical illustrations, rounded to six decimal places.
The last row is the analytic limit from \thref{th:discrete}.}
\label{tab:grid}
\begingroup\small
\renewcommand{\arraystretch}{1.12}
\begin{tabular}{@{}rrrr@{}}
\toprule
Cells & Lower bound in \eqref{eq:finitebound} & \(\Lambda(\theta_n)\)
     & Resampling rate \(1-b_*(\theta_n)\)\\
\midrule
  2 & 0.900316 & 1.000000 & 0.000000 \\
  8 & 1.336480 & 1.358866 & 0.264093 \\
 32 & 1.401187 & 1.404443 & 0.287974 \\
128 & 1.411824 & 1.412281 & 0.291926 \\
256 & 1.413162 & 1.413335 & 0.292454 \\
\midrule
Limit & \(\sqrt2\) & \(\sqrt2\) & \(1-1/\sqrt2\) \\
\bottomrule
\end{tabular}
\endgroup
\end{table}

To reproduce Table~\ref{tab:grid}, set \(a_j=\Phi^{-1}(j/n)\). Then
\(m_j=n(\varphi(a_{j-1})-\varphi(a_j))\), using zero density at infinity.
The tail probabilities determining \(P\) are
\[
  \sum_{k>i}P_{jk}
      =n\int_{a_{j-1}}^{a_j}
        \Phi\left(\frac{-\sqrt d\,a_i-t}{\sqrt{d-1}}\right)
                           \varphi(t)\dd t .
\]
The finite entries were computed by 64-point Gauss--Legendre
quadrature on each interval, truncating normal coordinates at \(\pm10\).
The limiting lower bound follows also from \(L^2\) convergence of
cell averages to \(\Phi^{-1}\) on \((0,1)\), by approximation with
continuous functions.

\section{Why the qualifications matter}\label{sec:examples}

\subsection{Local costs can vanish without endogeny}
For \(d\ge2\) take the deterministic increasing rule
\[
                        F(\xx)=(\max_i x_i)^d .
\]
It is stationary. On any \(J\), let \(t=\max J\) and take
\(\mu=\delta_t\). Each inverse cut \(c_t\) is either zero or
\(t^{1/d}>t\). Neither lies in \(J^\circ\), so the output cost in
\eqref{eq:costratio} vanishes for this scale. Thus \(\Lambda=0\),
yet the process is nonendogenous because it has no random innovations.
Even strict local slack cannot in general certify endogeny of the
unmodified law. Here thresholds move out of every fixed compact
subinterval or reach the boundary.

\subsection{An endogenous critical point}
Fix \(d\ge2\) and let \(r\in(0,1)\) solve \(r^d=1-r\).
With a uniform innovation \(V\), set
\begin{equation}\label{eq:binaryrule}
       F(\xx)=
       \begin{cases}
           r+(1-r)V, & \max_i x_i\le r,\\
           rV,       & \max_i x_i>r .
       \end{cases}
\end{equation}
This symmetric nonincreasing rule is stationary by the equation for
\(r\). For two independent boundaries updated with common innovations
under \(\thb\), let \(q_n\) be the probability that the first root lies
in \([0,r]\) and the second in \((r,1]\) after \(n\) updates. By symmetry
the opposite discrepancy has the same probability. Hence
\begin{equation}\label{eq:binaryiterate}
       q_0=r(1-r),\qquad q_{n+1}=b\big(r^d-(r-q_n)^d\big).
\end{equation}
The update is increasing, with derivative \(bd r^{d-1}\) at zero,
and strictly concave for \(b>0\). If the derivative is at most one,
\(q_n\downarrow0\). If it is larger, \(q_n\) stays bounded away from
zero, since the update is above the identity near zero and maps
\([0,q_0]\) into itself. For the latter inclusion use
\(r^d-(r-q_0)^d=r^d-r^{2d}=q_0\).
After one update equal bands give equal values, because the innovation
is shared. Equivalently, \(2q_n\) is twice the expected conditional
variance of the upper-band indicator given the first \(n\) levels
of innovations. Thus endogeny holds precisely for
\[
                         b\le b_*=\frac{1}{d r^{d-1}} .
\]
This is a nontrivial threshold, since
\(d r^{d-1}=d(1-r)/r>1\). Indeed
\((d/(d+1))^d>1/(d+1)\) by strict Bernoulli inequality, so
\(r<d/(d+1)\). The critical law here is endogenous.

\subsection{The exponent really can depend on the domain}
The next example prevents an interchange of the two quantifiers
\(\forall J\) and \(\exists s\) in \thref{th:main}.

\begin{proposition}\label{prop:twoexponents}
There is a symmetric, nonincreasing, endogenous binary rule with two
disjoint closed intervals \(J_-,J_+\subset(0,1)\) such that only \(s=1\)
works on \(J_-\), whereas \(s=2\) works and \(s=1\) fails on \(J_+\).
In particular no single exponent works on every domain, even allowing
the scale measure to vary.
\end{proposition}

\begin{proof}
Put \(a=1/1000\), \(p=4/5\), and \(\epsilon=1/100\). The rule uses
three cases selected by the innovation. All auxiliary uniforms below
are independent of the inputs and of the choice of case. Let \(B\)
be the distribution function of the sum of two independent uniforms
on \([0,1]\), with density \(B'(t)=(1-|t-1|)_+\).

\smallskip
\noindent\textit{Upper band, probability \(p\).}
Among \(x_1,x_2\), let \(k\) be the number of inputs at most \(a\).
Using two fresh uniforms \(V_1,V_2\), put
\[
      S=\sum_{i:x_i>a}x_i+a\sum_{j=1}^k V_j,\qquad
      F(x_1,x_2)=a+(1-a)(1-B(S)).
\]
This map is symmetric and nonincreasing for every innovation. When
an input rises past \(a\), a term \(aV_k\) is replaced by a value
above \(a\). Under uniform inputs, replacing all low inputs by fresh
samples from \([0,a]\) leaves the distribution of their sum unchanged
conditional on the set of low coordinates. Thus \(S\) has distribution
function \(B\), and the output is uniform on \([a,1]\).

\smallskip
\noindent\textit{Constant upper band, probability \(1-p-a\).}
The output is a fresh uniform on \([a,1]\), independent of the inputs.

\smallskip
\noindent\textit{Lower band, probability \(a\).}
Take \(T\) uniform on \([0,a]\), \(V\) an independent uniform on
\([0,1]\), and set \(r_0=\E T^2=a^2/3\). Use
\[
    F(x_1,x_2)=
      \begin{cases}
       a(1-r_0)+ar_0 V,& \max(x_1,x_2)\le T,\\
       a(1-r_0)V,& \max(x_1,x_2)>T .
      \end{cases}
\]
The first alternative has probability \(r_0\), so the output is uniform
on \([0,a]\). This completes the verification of stationarity and
monotonicity.

\smallskip
\noindent\textit{Endogeny.}
Take the fixed pair \(P_*\) of \lemref{lem:coupling}. Its two values
are in the same band almost surely since the innovation selects the band.
Write \(h(x)=(x-a)_+\). If both values of the changed input are low,
they give identical \(h\)-outputs. For \(a<x<y\), in the first case
of the rule the other summand is uniform on \([0,1]\), as it is either
the other high input or its uniform low replacement. By Cauchy--Schwarz,
\[
 \int_0^1 (B(y+t)-B(x+t))^2\dd t
    \le (y-x)^2\sup_{0\le u\le1}\int_0^1 B'(u+t)^2\dd t
    =\frac{7}{12}(y-x)^2 .
\]
The maximum is attained on the interval \([1/2,3/2]\) by symmetry
and unimodality. Thus \eqref{eq:var} gives
\[
  D_h(P_*)\le 2D_h(KP_*)\le \frac{7p}{6}(1-a)^2D_h(P_*).
\]
The factor is less than one. Only the lower band can still have
unequal values. If the probability of a disagreement is \(q\), it
is at most \(2aq\), since a disagreement requires the last case and
at least one unequal child pair. Hence \(q=0\).

\smallskip
\noindent\textit{The lower interval.}
Take \(J_-=[a/3,2a/3]\). For \(x<y\) inside it, the last case with
\(x<T<y\), the other input below \(a/3\), and \(V<1/3\) places the
two outputs on opposite sides of the whole of \(J_-\). This event
has probability \(a(y-x)/9\) for each coordinate. Every local scale
would therefore satisfy
\[
                g(y)-g(x)\ge \big(2a(y-x)/9\big)^{1/s}
                        \quad\text{for a.e. such pair}.
\]
For \(s>1\) this is impossible. Set \(y=x+t\) and integrate over
\(x\in(a/3,2a/3-t)\) for almost every small \(t>0\). The integral
of the increment is at most \(t\), while the lower bound is of order
\(t^{1/s}\). For \(s=1\) normalized Lebesgue measure on \(J_-\)
works directly. Only the last case can change the scaled output,
and only when \(T\) lies between the inputs. The total cost is at most
\(2(y-x)\), against an input increment \(3(y-x)/a\).

\smallskip
\noindent\textit{The upper interval.}
Let \(w(z)=z(1-z)\), \(J_+=\{w\ge\epsilon\}\), and
\(v=(w-\epsilon)_+\). This interval lies above \(a\).
Normalized Lebesgue measure on \(J_+\) works for \(s=2\) by the same
\(7/12\) estimate, since its scale is globally Lipschitz with its
maximum slope attained throughout \(J_+^\circ\). We show
\(2Lv(z)>v(z)\) on \(J_+\), which rules out \(s=1\) by
\eqref{eq:necessarytest} with \(\lambda=1\), or directly by
\lemref{lem:measure}.

For \(z\in J_+\), put \(z'=(z-a)/(1-a)\), \(u=B^{-1}(1-z')\),
and \(q=\min(u,2-u)\). In the first case, on the high part of the
input axis the cut is obtained from \(u-Y\), where \(Y\) is a uniform
other summand. Clipping to \([0,1]\) or changing a cut below \(a\)
does not affect \(v\), which vanishes there and at 1. The other cases
have zero contribution. By \(v(x)=v(1-x)\),
\[
  Lv(z)=p\int_0^q v(x)\dd x,\qquad
  w(z')=\frac{q^2}{2}\left(1-\frac{q^2}{2}\right).
\]
Since
\[
       \int_0^q w(x)\dd x-\frac23 w(z')=\frac{q^2(1-q)^2}{6}\ge0,
\]
and \(\ab{w(z)-w(z')}\le a/(1-a)\), we have
\[
      2Lv(z)-v(z)
        \ge \frac1{15}w(z')+\epsilon(1-2p q)-\frac{a}{1-a}.
\]
For \(q\le1/2\) this is at least \(\epsilon/5-1/999>0\).
For \(q\ge1/2\) we have \(w(z')\ge7/64\), so the bound is at least
\(7/960-3/500-1/999>0\). This proves the claimed incompatibility.
\end{proof}

\section{Other marginals and tree messages}\label{sec:extensions}

\subsection{An arbitrary real marginal}
Let \(\pi\) be a probability measure on \(\R\), \(A\) its distribution
function and \(Q\) its quantile on \((0,1)\). Suppose that a random
coordinatewise monotone rule \(f\) preserves \(\pi\) on independent
inputs. Give its maps the metric
\[
           d_\pi(f,g)=\int\min(1,\ab{f-g})\dd\pi^d ,
\]
which metrizes convergence in probability on the input space, and give
rule laws the corresponding weak topology. With an independent uniform
\(V\), define
\begin{equation}\label{eq:rank}
 R_V(y)=A(y-)+V\pi\{y\},\qquad
 F(\xx)=R_V\big(f(Q(x_1),\ldots,Q(x_d))\big).
\end{equation}
Only interior ranks matter. A bounded monotone version of \(F\) can be
extended to the closed cube. The extra innovation \(V\) is unnecessary
when \(\pi\) is atomless.

\begin{corollary}\label{cor:real}
The original law is a weak limit of endogenous stationary monotone
laws with marginal \(\pi\) if and only if its rank rule \eqref{eq:rank}
has local scales on every rational test domain. Endogeny itself is
equivalent for the two rules.
\end{corollary}

\begin{proof}
For \(X\sim\pi\) independent of \(V\), \(R_V(X)\) is uniform and
\(Q(R_V(X))=X\) almost surely. Indeed, each atom fills its interval
of ranks uniformly, and on the remaining ranks the usual quantile
and distribution function are inverse almost surely. Hence applying
\(R_{V_v}\) at each vertex gives the stationary lifted process, and
applying \(Q\) recovers the original one. Endogeny passes to the lift.
In the reverse direction, the entire family of extra uniforms is
independent of the original process and innovations. Conditioning out
these uniforms recovers measurability with respect to the original
innovations alone.

To see continuity of lifting among stationary laws, couple a weakly
convergent sequence so that \(d_\pi(f_n,f)\to0\) in probability.
This uses the separable space of measurable functions modulo
\(\pi^d\)-null sets with the convergence-in-probability metric.
On common independent \(\pi\)-inputs, the outputs \(Y_n,Y\) then
satisfy \(Y_n\to Y\) in probability, all with law \(\pi\). For any
atom \(y\) and \(t>0\),
\[
 \Prob(Y=y,\ Y_n\ne y)
 \le \Prob(\ab{Y_n-Y}>t)+\pi([y-t,y+t]\setminus\{y\}).
\]
First let \(n\to\infty\), then \(t\downarrow0\).
At nonatoms the distribution function is continuous. Treating finitely
many atoms at a time and making the remaining atomic mass arbitrarily
small shows \(R_V(Y_n)-R_V(Y)\to0\) in probability. Boundedness gives
convergence in mean and hence weak convergence of the lifted rule laws.

Necessity follows by lifting an approximating sequence and applying
\thref{th:main}. For sufficiency, independent resampling from \(\pi\)
lifts exactly to uniform resampling. Thus the explicit endogenous
approximations of \thref{th:main} project back to the required laws.
\end{proof}

For a finite ordered state space, \eqref{eq:rank} has a finite input
grid, with one interval per state of positive mass. Consequently the
matrix in Corollary~\ref{cor:gridmatrix} tests the closure in this
setting as well.

\subsection{Bounded offspring}
A random number of ordered children bounded by \(d\) can be included
in the innovation. Pad the update by ignoring unused coordinates.
Their terms in \eqref{eq:local} vanish. In the resampling construction
one can retain the sampled number of children and ignore all of them
when sending a fresh value. Independent innovations in unused subtrees
supply no information about the root. This gives the same criterion
with bounded random arity, including when its law is fixed.

\subsection{Symmetric edge messages}
Consider the infinite \((d+1)\)-regular tree. A
symmetric rule at a vertex sends a message along each directed edge
by using the incoming messages from its other \(d\) neighbors.
The same random map is used in each direction. When \(\theta\) is
endogenous, each message is a measurable function of the innovations
in the half-tree behind its edge. Symmetry gives an equivariant
construction from independent identically distributed vertex labels,
also called a factor of iid.

Select a vertex if all its outgoing messages exceed the corresponding
incoming messages. Two adjacent vertices cannot both be selected.
The incoming messages are independent uniforms from disjoint half-trees,
so the density of this independent set is
\[
            p(\theta)=\Prob\{F(\U_{-i})>U_i
                          \text{ for every }1\le i\le d+1\},
\]
where now \(\U\) has \(d+1\) coordinates. For deterministic maps
\(F,F'\) the two conditional probabilities differ by at most
\((d+1)\norm{F-F'}_1\), by conditioning on each \(\U_{-i}\) and
using a union bound. Hence \(p\) is continuous on rule laws.
By \thref{th:main}, its supremum over symmetric endogenous laws is
the maximum over symmetric laws satisfying the local inequalities.
This conclusion applies to this message construction. It makes no
optimality assertion among general factors of iid.

\par\medskip
\begingroup
\small\noindent\textbf{Acknowledgments.}\enspace The author thanks Gábor Pete.
\par\smallskip
\small\noindent\textbf{Use of AI.}\enspace
The model used was ChatGPT 6.3 Astra. The author takes full responsibility for the paper and its supplementary material.
\par\endgroup


\begin{thebibliography}{9}
\setlength{\itemsep}{.45em}
\small
\bibitem{AB}
D.~J. Aldous and A.~Bandyopadhyay.
A survey of max-type recursive distributional equations.
\emph{Annals of Applied Probability} \textbf{15} (2005), 1047--1110.
\doi{10.1214/105051605000000142}.

\bibitem{JPS}
T.~Johnson, M.~Podder and F.~Skerman.
Random tree recursions: Which fixed points correspond to tangible sets of trees?
\emph{Random Structures \& Algorithms} \textbf{56} (2020), 796--837.
\doi{10.1002/rsa.20895}.

\bibitem{KT}
V.~Kleptsyn and M.~Triestino.
Cut-off method for endogeny of recursive tree processes.
Preprint (2016).
\href{https://arxiv.org/abs/1610.06946}{\textsf{\small arXiv:1610.06946}}.

\bibitem{MSS}
T.~Mach, A.~Sturm and J.~M. Swart.
A new characterization of endogeny.
\emph{Mathematical Physics, Analysis and Geometry} \textbf{21} (2018), article 30.
\doi{10.1007/s11040-018-9288-y}.

\bibitem{Steele}
J.~M. Steele.
An Efron--Stein inequality for nonsymmetric statistics.
\emph{Annals of Statistics} \textbf{14} (1986), 753--758.
\doi{10.1214/aos/1176349952}.

\bibitem{Warren}
J.~Warren.
Dynamics and endogeny for recursive processes on trees.
\emph{Stochastics} \textbf{78} (2006), 327--341.
\doi{10.1080/17442500600922792}.
\end{thebibliography}
\end{document}